\documentclass[graybox]{svmult}

\usepackage{mathptmx}       % selects Times Roman as basic font
\usepackage{helvet}         % selects Helvetica as sans-serif font
\usepackage{courier}        % selects Courier as typewriter font
\usepackage{type1cm}        % activate if the above 3 fonts are
\usepackage{makeidx}         % allows index generation
\usepackage{graphicx}        % standard LaTeX graphics tool
\usepackage{multicol}        % used for the two-column index
\usepackage[bottom]{footmisc}% places footnotes at page bottom

\usepackage{amssymb}
\newcommand{\rr}{\mathbb R}
\newcommand{\zz}{\mathbb Z}

\makeindex             % used for the subject index
\begin{document}
	
	\title*{The $B$-equivalence method for totally delayed impulsive functional differential equations}
	\titlerunning{$B$-equivalence for totally delayed impulsive FDEs}
	\author{M. U. Akhmet}
	\institute{M. U. Akhmet \at Department of Mathematics, Middle East Technical University, 06800, Ankara, Turkey, \email{marat@metu.edu.tr}}

	\maketitle
	
	\begin{abstract} {We extend the method of $B$-equivalence \cite{a0,a10} to impulsive functional differential equations with variable moments of impulses in which the delay enters \emph{all three} components of the model: the differential equation, the impulse function, and the equations of the surfaces of discontinuity. Such systems  are called \emph{totally delayed}. 
	We obtain conditions for the absence of beating when the surfaces depend on the history of solutions, prove that the reduced impulse maps inherit boundedness, the Lipschitz property and periodicity, and derive existence, uniqueness and continuous dependence of solutions in the $B$-topology. As an application, we find sufficient conditions for the existence of a unique exponentially $B$-asymptotically stable periodic solution of quasilinear systems. A two-dimensional example is verified analytically and simulated numerically; the simulation also confirms the $B$-equivalence of the original and reduced systems to machine precision. The proposed algorithm can now be applied generally within the theory of discontinuous functional differential equations.}
		\end{abstract}

\section{Introduction and Preliminaries} \label{sec1} 

We propose an enhancement of the $B$-equivalence method for functional differential equations. The primary goal of this research is to provide a tool for the comprehensive exploration of issues related to functional differential equations with impulse effects. We aim to present the broadest possible model in this class.

In our study, we consider delays not only in the differential equations of functional type but also in the impulse functions and in the functions that describe the surfaces of discontinuity. Notably, delays in impact sets have not been considered in previous research. Therefore, we believe that the proposed details and algorithms for examining this class of equations will contribute significantly to what we refer to as scientific analysis.

In the future, results obtained through the proposed method and the corresponding algorithms can be interpreted as synthetic observations. In the present research, we establish theorems and lemmas on the existence and uniqueness of global solutions and on their continuity with respect to initial values. Additionally, we explore the existence and stability of periodic solutions of quasilinear models. 

It is significant that the concepts introduced and developed in our previous studies \cite{a0,a10} are now being applied effectively. This paper further extends what is referred to as the theory of differential equations with impulses. This theory encompasses not only various types of models with derivatives, both ordinary and partial, but also dynamical systems in the classical sense.

It is important to note that, while the $B-$equivalence method has been used in numerous articles, these articles often examined models that were not fully functional as dynamical equations, which undermined the effectiveness of the approach. 

The method proposed in this article for addressing functional differential equations with impulse effects may initially seem complex. However, we believe that many mathematicians who have already mastered $B$-equivalence for ordinary differential equations will find it easy to adapt this approach to functional differential equations with impulse effects at non-fixed moments of time. As a result, a significant number of unsolved problems of practical importance in various fields can be tackled using this universal method. We reaffirm that the method outlined in this article will be highly valuable both for applied problems and for formulating and solving theoretical issues.
We would like to emphasize that the $B$-equivalence method is designed to simplify the study of complex processes with discontinuities that occur at non-fixed moments of time. In this way, we follow the general trend in the theory of differential equations, where problems are reduced to much simpler models. We have largely succeeded in this endeavor for ordinary differential equations influenced by external factors. However, achieving the same for functional differential equations has proven much more challenging.

Given the complexity and labor-intensive nature of existing studies that do not use our $B$-equivalence method, we have decided to develop research pathways for the models considered in this work on the basis of the equivalence. We believe that this approach will provide the same clarity and efficiency that we have achieved for ordinary differential equations. Nevertheless, the complexity of the method will be evident in the discussion, and we ask the reader to bear in mind that the difficulties are still smaller than they would be without our approach.

The paper is organized as follows. Section~\ref{sec2} introduces the model and the hypotheses, and proves the absence of beating. In Section~\ref{sec3} the reduced system is constructed, and in Section~\ref{sec4} the $B$-equivalence is proved. Section~\ref{sec5} shows that Lipschitz continuity and periodicity are inherited by the reduced system. Existence, uniqueness and continuous dependence in the $B$-topology are proved in Sections~\ref{sec6} and \ref{sec7}. Periodic quasilinear systems are studied in Section~\ref{sec8}, and Section~\ref{sec9} contains an example with simulations.

\subsection{Motivation}

The method of $B$-equivalence for studying impulsive systems was first introduced in our paper \cite{a0} in 2003. In that work, we emphasized the significance of non-fixed moments of impact as the most general setting for modeling such systems. We employed a fundamental mathematical approach that reduces complex problems to simpler ones while preserving the essence of the final results.

Subsequently, this method was utilized to develop a global theory of differential equations with impulses occurring at variable moments, as well as to address discontinuous dynamical systems, as detailed in the book \cite{a10}. Our investigations covered various aspects, including the existence and uniqueness of solutions, as well as periodic, almost periodic, chaotic, and boundary value problems, all using the $B$-equivalence method.

The book lays the groundwork for completing a theory that encompasses all advances in ordinary, partial, and various other types of differential equations. It also offers tools for analyzing key problems in the theory of dynamical systems. We subsequently applied this method to investigate almost periodic solutions in recurrent neural networks \cite{ae}. The $B$-equivalence method has proven to be exceptionally effective for addressing grazing phenomena in discontinuous dynamical systems \cite{ak1, ak2, ak3}. In this context, we constructed a variational system around a grazing solution that depends on nearby solutions and examined the orbital stability of grazing cycles through linearization. This approach serves as an alternative to existing methods in the literature \cite{nord}. Our findings contribute to the mainstream theory of differential equations and dynamical systems. Moreover, these results can be extended to functional differential equations, which is one reason for the further development of our current findings. Integrating our results with the theory of functional differential equations \cite{diek,driver,hala, hale,kol,kras} represents a significant step toward the investigation of complex processes with discontinuities. Another interesting and rich source of problems is to revisit research papers with delays and fixed moments of impact  \cite{r11,r10}, making the time for impulses  variable and consequently more  close to reality and applications. 

Many mathematicians have recognized our algorithms as effective and have applied them to the analysis of differential equations and neural networks \cite{r2, r3, r4, r5, r6, r7, r8}. Notably, all existing results involving $B$-equivalence concern either models without deviating arguments, or models with delays only in the impulsive part, or models with deviations in the differential part but not in the impulsive part, which leads to switching systems \cite{r1, r6,r9}. For instance, consider the following system, which was carefully analyzed in \cite{r9}:
\begin{eqnarray} \label{b1}
	&&	x'(t)=f(t,x(t)), t \ge t_0 \ge 0, t \ne  \tau(x(t)),\nonumber\\
	&&x(t+)=C_kx(t-) + I_k(x(t-d_k)), t =\tau(x(t)), k \in \mathbb{Z},\nonumber\\
	&& x_(t_0 + \theta) = \phi(\theta), \theta \in [-d,0].
\end{eqnarray}
	It can be observed that system (\ref{b1}) has no delay in the function \( f(t,x) \) of the differential part, and the surface of discontinuity defined by \( t = \tau(x(t)) \) does not depend functionally on solutions. 

One more example illustrating the lack of generality can be found in the system described in \cite{r8}:

\begin{eqnarray} \label{b2}
	&&	x'(t) = f(t, x_t), \quad t \ne  \tau_k(x(t^-)), \nonumber\\
	&&	x(t^+) = I_k(x(t^-)), \quad t = \tau_k(x(t^-)), \nonumber\\
	&& x_{t_0} = \phi,
\end{eqnarray}
In this system, retardation is present only in the differential part, \( f(t, x_t) \), of the model, but not in the impulsive part or in the equations of the surfaces of discontinuity. Both papers, which employ the \( B \)-equivalence approach, are of considerable theoretical interest. However, they do not resolve the issues that arise in the most general formulations. Based on this analysis, both models can be classified as \textit{partially delayed impulsive systems}.

In contrast to the models presented in \cite{r1} and \cite{r8}, every function used in our model (\ref{e1}) includes the functional argument \( x_t \). Thus, the newly proposed system is, methodologically, a more general model. This is why we call it a \textit{totally delayed impulsive functional-differential equation}.

Thus, models (\ref{b1}) and (\ref{b2}) share a notable deficiency, which can also be observed in various previously published papers on \( B \)-equivalence. Most of these papers consider equations of the jump moments without deviations of the time argument. Some explicitly state that the method of \( B \)-equivalence cannot be applied to functional-differential equations. Therefore, this research aims to demonstrate that this method is universal and can be applied more comprehensively to impulsive functional-differential equations, and potentially to all types of discontinuous dynamics in modern mathematics.

These limitations of prior work arise because the model we propose is very difficult to study. We offer the most general form of impulsive functional differential equations, which makes further generalization impossible. This is the methodological advantage of our research.

There are problems that do not require $B$-equivalence, for instance, those treated by the second Lyapunov method \cite{az,din}. Nevertheless, for stability by linearization, periodic and almost periodic motions, integral manifolds, and, generally, for problems in which the solution operator has to be analysed, the reduction to fixed moments is a powerful instrument.

Our final remark on motivation, though by no means the least important, is that reducing the problem to systems with fixed moments of impulses lets us avoid sophisticated metrics, norms and topologies throughout the main body of the paper. Once $B$-equivalence is established, every difficulty caused by the variation of the moments of impulses goes away. We stress this at the outset so that the reader keeps it in mind from the very beginning.

\section{Description of the original model} \label{sec2} 

In this paper, we consider real vector-valued functions of a single time variable as solutions of impulsive functional-differential equations. A function is called piecewise continuous if its discontinuities are of the first kind and the set of moments at which these discontinuities occur has no accumulation points.

 Let \( \mathcal{P} \) denote the set of all piecewise continuous functions from \( \mathbb{R} \) to \( \mathbb{R}^n \), where \( \mathbb{R} \) denotes the set of all real numbers and \( n \) is a fixed natural number.
 
 We also fix a positive constant \( \omega \) and define \( \mathcal{C} \), the set of all piecewise continuous functions from the interval \([-\omega, 0]\) to \( \mathbb{R}^n \). It is evident that each function in \( \mathcal{C} \) can have only a finite number of points of discontinuity.
 
 Denoting by \( ||\cdot|| \) the Euclidean norm, we use the following functional norm for an element \( \phi \) of the set \( \mathcal{C} \): 
 \[
 ||\phi||_{\omega} = \max_{s \in [-\omega,0]} ||\phi(s)||.
 \]
 
 We specifically use functions from \( \mathcal{P} \) to form a subset of \( \mathcal{C} \) consisting of the functions \( x_t = x_t(s) = x(t+s) \), where \( s \in [-\omega, 0] \) and \( t \) is a fixed real number. Consequently, if \( x(t) \) is an element of \( \mathcal{P} \), then 
 \[
 ||x_t||_{\omega} = \max_{s \in [-\omega,0]} ||x(t+s)||.
 \]

The following functionals are the components of the model under discussion:

\[f:(\rr,\rr^n,\mathcal{C})\to \rr^n, I_i: (\rr^n,\mathcal{C})\to \rr^n, \tau_i: (\rr^n,\mathcal{C}) \to \rr, i  \in \zz,\] where $\zz$ denotes the set of all integers. 

Now, let us introduce the model:

\begin{eqnarray}
	&& x'= f(t,x,x_t), t \neq \tau_i(x,x_t),\nonumber\\
	&& \Delta x \vert_{t = \tau_i(x,x_t)}  =  I_i(x,x_t).
	\label{e1}
\end{eqnarray}
For a better understanding of the system under consideration, let us write it in more detail as

\begin{eqnarray}
	&& x'(t) = f(t,x(t),x_t), t \neq \tau_i(x(t),x_t),\nonumber\\
	&& \Delta x \vert_{t = \tau_i(x(t),x_t)}  =  I_i(x(t),x_t).
	\label{e2}
\end{eqnarray}
The differential equation under study is totally delayed in the sense that the function $x_t$ appears in all three components of the model: the differential equation $x'(t) = f(t,x(t),x_t);$ the jump condition $\Delta x \vert_{t = \tau_i(x(t),x_t)}  =  I_i(x(t),x_t);$ and the equation of the impact moments, $t = \tau_i(x(t),x_t).$ This choice of model makes it highly applicable and interesting for investigation. 

\subsection{Lipschitz conditions}

Let us describe the qualitative conditions needed for the analysis of the problems. First, we make a simplification in the Lipschitz conditions, which will make our discussion easier to follow. Namely, it is natural to say that the function $f$ in the system satisfies the Lipschitz condition in the second and third arguments if, for any vectors $x$ and $y$ and functions $\phi(t)$ and $\psi$ from $\mathcal{C},$ it holds that 
\[||f(t,x,\phi ) -f(t,y,\psi)|| \le l_1^f ||x-y||   +  l_2^f ||\phi -\psi||_{\omega}.\] 
However, because of the inequality $||x(t)-y(t)|| \le ||x_t-y_t||_{\omega},$ we shall use in what follows the more compact inequality 
\[ |f(t,x(t),x_t) -f(t,y(t),y_t|| \le   l_f ||x_t-y_t||_{\omega}, \] where  $l_f = l_1^f + l_2^f.$
Similarly, the following relations are basic for the research:
\[ |I_i(x,\phi) -I_i(y,\psi)|| \le  l_1^I ||x-y||   +  l_2^I ||\phi -\psi||_{\omega}, \]
\[ |\tau_i(x, \phi) -\tau_i(y,\psi|| \le l_1^{\tau} ||x-y||   +  l_2^{\tau}  ||\phi -\psi||_{\omega},\]
for all $i \in \mathbb{Z},x,y, \in \mathbb{R}^n, \phi,\psi \in \mathcal{C},$ and
\[ |I_i(x(t),x_t) -I_i(y(t),y_t|| \le  l_1^I ||x(t)-y(t)||   +  l_2^I ||x_t-y_t||_{\omega}  \le l_I||x_t-y_t||_{\omega}.\]
\[ |\tau_i(x(t),x_t) -\tau_i(y(t),y_t|| \le l_1^{\tau} ||x(t)-y(t)||   +  l_2^{\tau}  ||x_t-y_t||_{\omega} \le l_{\tau} ||x_t-y_t||_{\omega},\]
which are valid for all indices.

In this study, we assign individual Lipschitz constants to the various components of the model, namely, the differential equation, the impulse functions, and the surfaces of discontinuity. This approach enhances our understanding of the role that Lipschitz constants play in the process. However, in future work, one can simplify the approach by assuming that these constants are uniform across all components. This assumption would considerably streamline the formulation and application of the results obtained.

\subsection{Absence of beating  for functional differential equations}

For a constructive discussion of the current research problems and future investigations, it is important to consider the circumstances under which there is no ``beating'' of solutions against surfaces of discontinuity \cite{a10}. To our knowledge, no conditions have been identified that describe the absence of such beating when the surfaces are functionally dependent on the solutions. That is, totally delayed impulsive systems.  In the next lemma, we address this gap. 

For brevity, we assume that all solutions intersect the surfaces at least once. Our goal is to establish conditions under which these intersections occur at most once. Conditions that guarantee that an intersection occurs are discussed in detail in our book \cite{a10}.

The verification of the next assertion parallels the discussion in the book but requires a more careful examination. Therefore, we present the lemma in full here.

We use the following notation: \( M_f = \sup_{\mathbb{R} \times \mathbb{R}^n \times \mathcal{C}} ||f(t,x,\psi)|| \). 

\begin{lemma} \label{abslem}
Assume that 
	\begin{eqnarray}
		&& \quad  \quad l_{\tau}M_f <1,  	\label{abs1}
	\end{eqnarray}
	and the inequality 
	\begin{eqnarray}
	&& \quad  \tau_i(x + I_i(x,\phi),\phi) \le \tau_i(x,\phi),
		\label{abs2}
	\end{eqnarray}
is valid for  all indices and $(x,\phi) \in \mathbb{R}^n\times \mathcal{C}.$  

Then there is no beating phenomenon for system (\ref{e1}).
\end{lemma}
\begin{proof} There are two scenarios that involve multiple crossings of a surface of discontinuity by a solution. The first scenario occurs when the solution intersects the surface at a moment \( s \) and then meets the surface again at a later moment \( s_1 \), where \( s_1 > s \). The second scenario arises when, at the moment of intersection, the solution jumps and then either returns to the same surface or falls behind it. Condition (ii) excludes the possibility of such an intersection in either of these cases.
	
	It is important to note that the equality \(\tau_i(x(t) + I_i(x(t), x_t), x_t) = \tau_i(x(t), x_t)\), the equation of \textit{instantaneous re-intersection}, does not indicate a beating phenomenon. After the jump, the solution is at the position \(x(t^+)\), from which it evolves according to the differential equation and thereby moves away from the surface. In other words, we understand beating, more precisely, as the occurrence of multiple jumps, which is not the case here.
	
Let us assume that condition (ii) holds. At time \( s \), the solution is positioned in front of the surface. We examine this situation closely and, for the sake of contradiction, assume that a solution \( x(t) \) intersects the surface \( t = \tau_j(x, x_t) \) twice, namely, at the moments \( s \) and \( s_1 \), where \( s < s_1 \). We analyze the behavior of the solution in the interval \( (s, s_1] \).
	We have that 
\[0 <s_1-s = \tau_j(x(s_1),x_{s_1}) - \tau_j(x(s),x_{s})  \le l_{\tau}\|x_{s_1} -x_{s}\|_{\omega} \]
\[ \le l_{\tau}\max_{-\omega \le \eta \le 0}\|x(s) +  \int_{s}^{s_1+\eta} f(\zeta,x(\zeta),x_{\zeta})d\zeta  - x(s) - \int_{s}^{s+\eta} f(\zeta,x(\zeta),x_{\zeta})d\zeta\| =  \]
\[  l_{\tau}\max_{-\omega \le \eta \le 0}\|  \int_{s +\eta}^{s_1+\eta} f(\zeta,x(\zeta),x_{\zeta})d\zeta \le  l_{\tau}M_f(s_1 -s) . \]

The last inequality contradicts (\ref{abs1}). The assertion is proved.  $\Box$

\end{proof}

To fully introduce the model, it is essential to describe the locations of the surfaces of discontinuity within the time-space domain.

The following properties are assumed to hold throughout this research. First, we assume that each surface is bounded in time. Specifically, for each index, the values $\sup_{\mathbb{R}^n,\mathcal{C}} \tau_i(x,\phi)$ and $\inf_{\mathbb{R}^n,\mathcal{C}} \tau_i(x,\phi)$ are real numbers. Moreover, the surfaces are ordered such that 

\[  \sup_{\rr^n,\mathcal{C}} \tau_i(x,\phi) < \inf_{\rr^n,\mathcal{C}} \tau_{i+1}(x,\phi).  \]

\section{The reduced $B$-equivalent  system} \label{sec3}

We now introduce the following functional-differential equation with fixed moments of impulses \(\theta_i\):
\begin{eqnarray}
	&& y' = f(t,y,z_t), t \neq \theta_i,\nonumber\\
	&& \Delta y \vert_{t = \theta_i}  =  J_i(y,y_{\theta_{i}}),
	\label{e3}
\end{eqnarray}
where $i$ runs over all integers. This system is \textit{the reduced} system for (\ref{e1}) within the \(B\)-equivalence framework.

\textit{On the choice of the fixed impulse moments.} We assume that \(\theta_i = \inf_{\mathbb{R}^n, \mathcal{C}} \tau_i(x, \phi)\) for all indices.  Our research indicates that, instead of this choice, one can take $\theta_i = \sup_{\mathbb{R}^n, \mathcal{C}} \tau_i(x, \phi)$. However, in general, this gives no advantage within the framework of the method. In other words, the form of the equations of the surfaces is not significant, since one can always adjust the constants to fit the analysis. 	
	Additionally, in our previous results on the method, we also used a different form of the surfaces of discontinuity, namely, $t = \theta_{i} + \tau_i(x)$, or, in the current functional context, $t = \theta_{i} + \tau_i(x,x_t)$. Assuming that the functions $\tau_i$ are positive, we can see that $\inf_{\mathbb{R}^n,\mathcal{C}} (\theta_{i} + \tau_i(x,x_t)) = \theta_{i}$. Consequently, the current formulation of the equations encompasses other possible approaches as well.

\textit{A triple of new components.} To fully understand the proposed method and its applications, it is essential to consider three key elements of the equivalent systems. First, we need to define a function \( z(t) \) on the intervals of inconsistency, that is, between \( \theta_i \) and \( \eta_i \). Second, we must introduce the impulse functions \( J_i \). Finally, we must specify the fixed moments of time \( \theta_i \). 
	
	In summary, we are dealing with the triple of components \( (z, J, \theta) \). To study the original model, it will be necessary to transfer properties such as differentiability, Lipschitz continuity, and periodicity, if needed, to the elements of this triple.

In what follows, we describe how the entries $J_i$ and $z(t)$ of the reduced equation are defined.  

\textit{Definition of the function $z(t)$.} Let us start with the function $z(t).$ If a solution $y(t)$ of the system has been constructed up to the fixed moment $\theta_i,$ then one considers the solution $u_i(t)= u(t,\theta_{i},y_{\theta_{i}})$ of the functional differential equation 
\begin{eqnarray}
	&& u' = f(t,u,u_t).
	\label{e4}
\end{eqnarray}
Denote by $\eta_i$ the moment at which this solution meets the surface $t = \tau_i(u,u_t).$ Carrying out the construction for all indices, we obtain the strictly ordered sequence  $\ldots\theta_{i} <\eta_{i}<\theta\ldots.$  Now, the function is defined  as 
	$z(t)=u_i(t)= u(t,\theta_{i},y_{\theta_{i}})$  on the interval of inconsistency $[\theta_i,\eta_{i})$ and $z(t) =y(t)$ on the complementary intervals $[\eta_i,\theta_{i+1}), i \in \zz.$ Thus, the function $z(t)$ is defined on the whole real axis. 
	
	\textit{Construction of the jump functions $J_i(y(\theta_{i}),y_{\theta_i)})$.} Now it is time to determine the maps $J_i(y(\theta_{i}),y_{\theta_i)})$ in (\ref{e3}).  Assume again that a solution $y(t)$ exists up to a moment $\theta_i,$ and $y_{\theta_i}$ (and, consequently, $y(\theta_{i})$) is given. Consider again the solution $u_i(t)$ introduced above. One can easily see that the function $z(t)$ is now determined up to $\eta_i.$  Determine  the solution  $v_i(t) =v(t,\eta_{i},u(\eta_i) + I_i(u(\eta_i),u_{\eta_i})), \theta_{i} \le t \le \eta_{i},$ of the ordinary differential equation 
        \begin{eqnarray}
    	&& v' = f(t,v,u_t).
    	\label{e5}
    \end{eqnarray}
    
    \begin{remark} One can easily verify that the conditions of Theorem \ref{existence} are sufficient for the existence and uniqueness of the solutions $u_i(t)$ and $v_i(t)$ of the functional-differential equation (\ref{e4}) and the ordinary differential equation  (\ref{e5}), respectively.    
    \end{remark}
    
     Now, we set
    \begin{eqnarray}
    	&& J_i(y(\theta_{i}),y_{\theta_i})= v_i(\theta_i)-y(\theta_i).
    	\label{e6}
    \end{eqnarray}
  Thus, one of the fundamental elements of the reduced system has been defined. In the following sections, we demonstrate that, under certain conditions, some qualitative properties of the initial system are inherited by the maps.
  
  Let us rephrase the definition of the map using the integral representation of the equations. This form will be very useful for investigating the qualitative properties of the impulsive dynamics:
  
  \begin{eqnarray}
  	&& J_i(y(\theta_{i}),y_{\theta_i})= \int_{\theta_{i}}^{\eta_{i}}f(p,u_i(p),u_{ip})dp +I_i(y(\theta_{i})+ \nonumber\\
  	&&\int_{\theta_{i}}^{\eta_{i}}f(p,u_i(p),u_{ip})dp) +\int_{\eta_{i}}^{\theta_{i}}f(p,v_i(p),u_{ip})dp =  \nonumber\\ &&\int_{\theta_{i}}^{\eta_{i}}f(p,u(p,\theta_{i},y_{\theta_{i}}),u_{ip})dp +I_i(y(\theta_{i})+
  	\int_{\theta_{i}}^{\eta_{i}}f(p,u(p,\theta_{i},y_{\theta_{i}}),u_{ip})dp,u_{\eta_i}) + \nonumber\\ 
  	&&    \int_{\eta_{i}}^{\theta_{i}}f(p,v(p,\eta_{i},u(\eta_i) + I_i(u(\eta_i),u_{\eta_i})),u_{ip})dp.
  	\label{e7}
  \end{eqnarray}     
  
    \section{Formulation and proof of $B-$equivalence} \label{sec4} 
    
Now we can formulate the main concept of the research. We require that each solution of system (\ref{e1}) have a counterpart in the reduced equation (\ref{e3}), that is, a solution of the reduced equation that coincides with the original one everywhere except possibly at moments from the \textit{intervals of inconsistency}  $[\theta_i,\eta_{i}], i \in \zz.$ Conversely, we require that for each solution of the reduced equation (\ref{e3}) one can find a solution of (\ref{e1}) that coincides with it everywhere except possibly on the intervals of inconsistency. If these conditions are satisfied, we call the systems \textit{B-equivalent}.  Since the relations governing the model are given, it suffices to verify certain dynamical properties of the reduced equation with constant impact moments, which is much easier than for the system with variable impact moments. One can then conclude that the same properties hold for the original model by virtue of the equivalence.

\begin{theorem}\label{t1}  Systems  (\ref{e1}) and (\ref{e3}) are B-equivalent.
\end{theorem} 
\begin{proof} It follows from the conditions of the theorem that it only remains to prove that the following implications are valid for all indices:
	
	\begin{eqnarray}
		&& 	 x_{\theta_{i}} = y_{\theta_{i}}    \Rightarrow  x_{\eta_{i}} = y_{\eta_{i}}.		
		\label{equiv}
	\end{eqnarray}

	First, we check that $x(\eta_i+) = y(\eta_i).$ One has that 
	
	\begin{eqnarray}
		&& x(\eta_i+) = x(\theta_i) + \int_{\theta_{i}}^{\eta_{i}}f(s,x(s),x_s)ds + I_i(x(\eta_{i}),x_{\eta_i}) =\nonumber\\
		&& x(\theta_i) +  \int_{\theta_{i}}^{\eta_{i}}f(s,u_i(s),u_{is})ds + I_i(u_i(\eta_{i}),u_{i\eta_i}),\nonumber\\
		\label{e9}
	\end{eqnarray}
	
	and 
	
	\begin{eqnarray}
		&& y(\eta_i) =  x(\theta_i) + J_i( x(\theta_i),x_{\theta_i}) + \int_{\theta_{i}}^{\eta_{i}}f(s,y(s),z_s)ds = 	\nonumber\\
		&& x(\theta_i) +  \int_{\theta_{i}}^{\eta_{i}}f(p,u_i(p),u_{ip})dp +I_i(y(\theta_{i})+ \nonumber\\
		&&\int_{\theta_{i}}^{\eta_{i}}f(p,u_i(p),u_{ip})dp) +\int_{\eta_{i}}^{\theta_{i}}f(p,v(p),u_{ip})dp + \int_{\theta_{i}}^{\eta_{i}}f(s,y(s),z_s)ds = \nonumber\\
		&& x(\theta_i) +  I_i(u_i(\eta_{i}),u_{i\eta_i})   +  \int_{\theta_{i}}^{\eta_{i}}f(p,u_i(p),u_{ip})dp +  \int_{\eta_{i}}^{\theta_{i}}f(p,v_i(p),u_{ip})dp + \nonumber\\
		&& \int_{\theta_{i}}^{\eta_{i}}f(s,y(s),z_s)ds =   x(\theta_i) +  I_i(u_i(\eta_{i}),u_{i\eta_i})  + \nonumber\\ &&\int_{\theta_{i}}^{\eta_{i}}f(p,u_i(p),u_{ip})dp) + \int_{\eta_{i}}^{\theta_{i}}f(p,v(p),u_{ip})dp +\nonumber\\
		&&  \int_{\theta_{i}}^{\eta_{i}}f(s,y(s),z_s)ds =  x(\theta_i) +  I_i(u_i(\eta_{i}),u_{i\eta_i})   +  \int_{\theta_{i}}^{\eta_{i}}f(p,u_i(p),u_{ip})dp + \nonumber\\
		&&  \int_{\eta_{i}}^{\theta_{i}}f(s,y(s),z_s)ds + \int_{\theta_{i}}^{\eta_{i}}f(s,y(s),z_s)ds =  \nonumber\\  
		&& x(\theta_i) +  \int_{\theta_{i}}^{\eta_{i}}f(s,u_i(s),u_{is})ds + I_i(u_i(\eta_{i}),u_{i\eta_i}).
		\label{e10}
	\end{eqnarray}
	
	Comparing (\ref{e9}) and  (\ref{e10}), we find that $x(\eta_i+) = y(\eta_i).$ Now, the equality $x_{\eta_{i}} = y_{\eta_{i}}$ follows from the construction of the solution $v(t)$ of equation (\ref{e4}). The theorem is proved. $\Box$
	
\end{proof}

\section{How the equivalence   can be useful} \label{sec5} 

The effectiveness of the reduced system for analysis primarily stems from the fact that, under certain assumptions, it inherits the qualitative properties of the original model. These properties make it possible to apply algorithms designed for systems with fixed impact moments, which are generally less complex. Since the corresponding solutions of the original and reduced models coincide everywhere except within intervals of inconsistency, we can draw conclusions about the initial equation.

To emphasize the strength of this method, it is essential to note that systems with fixed impulse moments have the same solutions as the integral equations known as Cauchy representations. Another inherited feature is the Lipschitz condition, which needs to be extended to all newly constructed elements of the reduced system. In this research, we also focus on another property, periodicity, and demonstrate how it is preserved under the equivalence.

\subsection{A Cauchy representation for the reduced model}

 The main advantage of $B-$equivalence is that, for system (\ref{e3}), one can consider the following integral equation \cite{a10}: 

\begin{eqnarray}
	&& y(t) = y(t_0) + \int_{t_0}^{t} f(p,y(p),z_p)dp + \sum_{t_0\le \theta_{i}<t}  J_i(y(\theta_{i}),y_{\theta_{i}}).
	\label{e8}
\end{eqnarray}
Formula (\ref{e8}) can be interpreted as a Cauchy representation of solutions of system (\ref{e3}). This means that the solutions of models (\ref{e3}) and (\ref{e8}) are identical.

In the following discussion, we consider the properties of the maps \(J_i\) and the behavior of the functions \(u(t,\theta_{i},y(\theta_{i}))\) as solutions of equation (\ref{e4}). This will make our analysis more straightforward. We demonstrate that the maps and solutions retain all the necessary properties of the components of the original system (\ref{e1}). These properties include continuity, differentiability, Lipschitz continuity, periodicity, almost periodicity, the existence of manifolds in the solution space, chaotic features, and others \cite{a10}. Consequently, by returning to the original model, we can provide comprehensive research results that align with the requirements of the problem.

\textit{On Piecewise Continuity as an Essential Feature of Solutions and Initial Functions.}  It is essential to understand that the solutions to the functional differential equations we are examining are piecewise continuous functions. As a result, the initial functions must also be piecewise continuous. The methods employed to study functional differential equations with continuous solutions remain largely unchanged, particularly those based on integral operators, and these methods are applicable in our case as well.

However, it is crucial to recognize that not only are the solutions discontinuous at certain moments, but their derivatives are also piecewise continuous. Notably, the discontinuities in the derivatives do not necessarily occur at the same moments as the discontinuities in the solutions. We can disregard possible accumulation points of the discontinuities of the derivatives, since such accumulation could occur only at infinity, that is, as time tends to infinity. Hence, for problems analyzed on finite time intervals, no additional conditions are needed to rule out accumulation points for the set of derivative discontinuity points.

It is also important to note that, in the study of oscillatory processes, the absence of accumulation points follows automatically from assumptions about the structure of the differential equations and conditions on the solutions, such as periodicity and almost periodicity. Therefore, at the initial stage of our discussion, we will not address the possibility of accumulation points in these processes.

\subsection{Periodicity}

One of the theoretical benefits of our method is that properties of the original impulsive system with non-fixed moments of discontinuity are inherited by the reduced equation with fixed impulse moments. In the present investigation, we demonstrate this for periodicity. 

\begin{lemma} \label{lemper}
	Assume that system (\ref{e1}) is periodic, that is, there exist  a positive  real number $T$ and a positive  integer $m$ such that 
	\begin{itemize}
		\item $f(t+T,x,\phi)= f(t,x,\phi);$ 
		\item $I_{i+m}(x,\phi)= I_{i}(x,\phi);$
		\item $\tau_{i+m}(x,\phi) = \tau_{i}(x,\phi) +T,$
		\end{itemize}
	for all $(t,x,\phi) \in \mathbb{R}\times\mathbb{R}^n\times\mathcal{C}$ and indices $i.$  
	
	Then the reduced system (\ref{e3}) is also periodic, that is,  
	\begin{itemize}
		\item $u_{i+m}(t+T) = u(t+T,\theta_{i}+T,y_{\theta_{i+m}})= u(t,\theta_{i},y_{\theta_{i}})= u_{i}(t),$ 
		\item $v(t+T,\eta_{i+m},u(\eta_{i+m}) + I_{i+m}(u(\eta_{i+m}),u_{\eta_{i+m}})) =  v(t,\eta_{i},u(\eta_{i})+ I_i(u(\eta_{i}),u_{\eta_{i}}))$ \\ for   $t \in [\theta_{i},\eta_{i}]$ and all indices;
		\item $J_{i+m}(y,y_t)= J_{i}(y,y_t),$
		\item $ \theta_{i+m} = \theta_{i} + T,$ for all indices, and functions from $\mathcal{P}.$
\end{itemize}	 
\end{lemma}
\begin{proof} Indeed, we have that 
	$\theta_{i+m}= \inf_{\rr^n,\mathcal{C}} \tau_{i+m}(x,\phi) = \inf_{\rr^n,\mathcal{C}} (\tau_{i}(x,\phi)+T) = \inf_{\rr^n,\mathcal{C}} \tau_{i}(x,\phi)+T = \theta_{i} +T.$  That is, the $(T,m)$-property for the reduced impulsive system is valid \cite{a10}. 
	Next, we verify that  $J_{i+m}(y(\theta_{i+m}),y_{\theta_{i+m}}) = J_{i}(y(\theta_{i}),y_{\theta_{i}} )$ under the condition $y_{\theta_{i+m}} = y_{\theta_{i}}.$ 
	
	Let us  consider the solution    $u_{i+m}(t)= u(t,\theta_{i+m},y_{\theta_{i+m}}), i \in \mathbb{Z},$ of the  functional  differential  equation (\ref{e4}), where
	$t \in [\theta_{i+m},\eta_{i+m}].$ Using the periodicity of system (\ref{e4}), one finds that
	$u_{i}(t)= u(t,\theta_{i},y_{\theta_{i}}) = u(t+T,\theta_{i}+T,y_{\theta_{i+m}}) = u_{i+m}(t+T),$  for $t \in [\theta_{i},\eta_{i}],$   and 
	$\eta_{i+m} = \eta_{i} +T.$ Similarly, one can check that  $v(t+T,\eta_{i+m},u(\eta_{i+m}) + I_{i+m}(u(\eta_{i+m}),u_{\eta_{i+m}})) =  v(t,\eta_{i},u(\eta_{i})+ I_i(u(\eta_{i}),u_{\eta_{i}}))$. 
	
	Now, one can write that 
	\begin{eqnarray}
		&& J_{i+m}(y(\theta_{i+m}),y_{\theta_{i+m}})=  \int_{\theta_{i+m}}^{\eta_{i+m}}f(p,u(p,\theta_{i+m},y_{\theta_{i+m}}),u_{(i+m)p})dp +\nonumber\\
		&&I_{i+m}(y(\theta_{i+m})+
		\int_{\theta_{i+m}}^{\eta_{i+m}}f(p,u(p,\theta_{i+m},y_{\theta_{i+m}}),u_{(i+m)p})dp,u_{\eta_{i+m}}) + \nonumber\\ 
		&&    \int_{\eta_{i+m}}^{\theta_{i+m}}f(p,v(p,\eta_{i+m},u(\eta_{i+m}) + I_{i+m}(u(\eta_{i+m}),u_{(i+m)p})dp = \nonumber\\
		&&  \int_{\theta_{i}+T}^{\eta_{i}+T}f(p,u(p,\theta_{i}+T,y_{\theta_{i}}),u_{(i+m)p})dp +\nonumber\\
		&&I_{i}(y(\theta_{i})+ 	\int_{\theta_{i}+T}^{\eta_{i}+T}f(p,u(p,\theta_{i}+T,y_{\theta_{i}}),u_{(i+m)p})dp,u_{\eta_{i+m}}) + \nonumber\\ 
		&&    \int_{\eta_{i}+T}^{\theta_{i}+T}f(p,v(p,\eta_{i}+T,u(\eta_{i}+T) + I_{i}(u(\eta_{i}+T),u_{\eta_{i}+T})),u_{(i+m)p})dp = \nonumber\\
		% 	&&  \int_{\theta_{i}}^{\eta_{i}}f(p+T,u(p+T,\theta_{i}+T,y_{\theta_{i}}),u_{ip})dp +\nonumber\\
		% 	&&I_{i}(y(\theta_{i})+ 	\int_{\theta_{i}}^{\eta_{i}}f(p+T,u(p+T,\theta_{i}+T,y_{\theta_{i}}),u_{ip})dp,u_{\eta_{i}}) + \nonumber\\ 
		% 	&&  \int_{\eta_{i}}^{\theta_{i}}f(p+T,v(p+T,\eta_{i}+T,u(\eta_{i}+T) + I_{i}(u(\eta_{i}+T),u_{\eta_{i}+T})),u_{ip})dp = \nonumber
		&&  \int_{\theta_{i}}^{\eta_{i}}f(p,u(p,\theta_{i},y_{\theta_{i}}),u_{ip})dp +\nonumber\\
		&& I_{i}(y(\theta_{i})+ 	\int_{\theta_{i}}^{\eta_{i}}f(p,u(p,\theta_{i},y_{\theta_{i}}),u_{ip})dp,u_{\eta_{i}}) + \nonumber\\ 	 &&\int_{\eta_{i}}^{\theta_{i}}f(p,v(p,\eta_{i},u(\eta_{i}) + I_{i}(u(\eta_{i}),u_{\eta_{i}})),u_{ip})dp = J_{i}(y(\theta_{i}),y_{\theta_{i}}).
		\label{e15}
	\end{eqnarray}
	Thus, the periodicity of the reduced system is proved. $ \Box$
\end{proof}

\subsection{Lipschitz conditions for the reduced system}

In the book \cite{a10}, we observed that many qualitative properties of the initial system are valid for the reduced system when applying the $B$-equivalence method. These properties include various forms of smoothness (including analyticity), boundedness of solutions, recurrence, and more. One of the most robust and widely applicable conditions is the Lipschitz condition. In this section, we demonstrate that the inheritance paradigm holds for this property.

	Consider  a subset ${\mathcal D}$  of  $\rr \times \rr^n \times {\mathcal C}$ and introduce a  continuous functional $f:{\mathcal D} \to  \rr^n.$  In general, one may assume that  ${\mathcal D} = J \times G \times E,$ where  $J \subseteq  \rr,  G$  and $E$ are  subsets  of $\rr^n$    and   ${\mathcal C}$   respectively. Nevertheless, here we assume  without loss of generality that  ${\mathcal D}= \rr \times \rr^n \times {\mathcal C}.$

	In addition to the conditions on the surfaces of discontinuity mentioned above, we need the existence of a positive number $h$ such that
	
	\[\sup_{\rr^n,\mathcal{C}} \tau_i(x,\phi) -\inf_{\rr^n,\mathcal{C}} \tau_i(x,\phi) \le h\] for all indices. The constant $h$ can be interpreted as the ``flatness'' of the surfaces.

\begin{lemma} For all indices, it holds that \begin{eqnarray} \label{a1}
	&&||u_i^{(2)}(t)-u_i^{(1)}(t)|| =||u(t,\theta_{i},y^{(2)}_{\theta_{i}} - u(t,\theta_{i},y^{(1)}_{\theta_{i}})|| \le e^{l_f(t-\theta_i)} ||y_{\theta_{i}}^{(2)} - y_{\theta_{i}}^{(1)}||_{\omega} \le \nonumber\\
	&& e^{l_fh} ||y_{\theta_{i}}^{(2)} - y_{\theta_{i}}^{(1)}||_{\omega},
	\end{eqnarray}
	and 
	 		\begin{eqnarray} \label{a2}
	 		&& ||u_{it}^{(2)}-u_{it}^{(1)}||_{\omega}  \le e^{l_f(t-\theta_i)} ||y_{\theta_{i}}^{(2)} - y_{\theta_{i}}^{(1)}||_{\omega} \le e^{l_fh} ||y_{\theta_{i}}^{(2)} - y_{\theta_{i}}^{(2)}||_{\omega},
	 	\end{eqnarray}
	 	for all common moments in the intervals of inconsistency.
   \label{lem1}
\end{lemma}

\begin{proof} Applying the integral representation of the equation and the Lipschitz condition, one can write
	
	\[||u_i^{(2)}(t)-u_i^{(1)}(t)|| \le ||y_{\theta_{i}}^{(2)} - y_{\theta_{i}}^{(1)}||_{\omega}  + \int_{\theta_{i}}^{t}l_f||u_{ip}^{(2)}-u_{ip}^{(1)}||_{\omega}  dp. \]
	
	From this inequality, it follows  that 
		\[||u_{it}^{(2)})-u_{it}^{(1)}||_{\omega} \le ||y_{\theta_{i}}^{(2)} - y_{\theta_{i}}^{(1)}||_{\omega}  + \int_{\theta_{i}}^{t}l_f||u_{ip}^{(2)}-u_{ip}^{(1)}||_{\omega} dp,\]
		
	Indeed, assume, on the contrary, that there exists $t_1$ such that
		\begin{eqnarray} \label{c1}
			&&||u^{(2)}_{it_1}-u^{(1)}_{it_1}||_{\omega} > ||y_{\theta_{i}}^{(2)} - y_{\theta_{i}}^{(1)}||_{\omega}  + \int_{\theta_{i}}^{t_1}l_f||u_{ip}^{(2)}-u_{ip}^{(1)}||_{\omega}dp.
		\end{eqnarray}
		
		 Then, by the first inequality, we have that there exists $t_1 - \omega \le t_2 < t_1$ such that 	\[||u_i^{(2)}(t_2)-u_i^{(1)}(t_2)|| = ||u^{(2)}_{it_1}-u^{(1)}_{it_1}||_{\omega},\]
		 
		 and \[ ||u^{(2)}_{it_1}-u^{(1)}_{it_1}||_{\omega} \le  ||y_{\theta_{i}}^{(2)} - y_{\theta_{i}}^{(1)}||_{\omega}  + \int_{\theta_{i}}^{t_2}l_f||u_{ip}^{(2)} - u_{ip}^{(1)}||_{\omega} dp \le \]
		\[ ||y_{\theta_{i}}^{(2)} - y_{\theta_{i}}^{(1)}||_{\omega}  + \int_{\theta_{i}}^{t_1}l_f||u_{ip}^{(2)}-u_{ip}^{(1)}||_{\omega}dp. \]
		
		This contradicts (\ref{c1}) and  proves that 
			\[||u_{it}^{(2)}-u_{it}^{(1)}||_{\omega} \le ||y_{\theta_{i}}^{(2)} - y_{\theta_{i}}^{(1)}||_{\omega}  + \int_{\theta_{i}}^{t}l_f||u_{ip}^{(2)}-u_{ip}^{(1)}||_{\omega} dp. \]
			for all considered arguments.
			Now, denote $w(t)= ||u_{it}^{(2)}-u_{it}^{(1)}||_{\omega}$ and apply the Gronwall--Bellman lemma to complete the proof. $\Box$	
\end{proof}

\begin{remark}
	In the following sections, we apply the technique of the last lemma without explicitly mentioning it.
\end{remark}

	\begin{lemma}Let \( u_i^{(1)}(t) = u(t, \theta_i, y^{(1)}_{\theta_{i}}) \) and \( u_i^{(2)}(t) = u(t, \theta_i, y^{(2)}_{\theta_{i}}) \) be solutions of equation (\ref{e4}), and let the moments of intersection of these solutions with the surface of discontinuity \( t = \tau_i(y(t), y_t) \) be denoted by \( \eta_{i}^{(1)} \) and \( \eta_{i}^{(2)} \), respectively. Then the moments of intersection satisfy the following relation:
		\begin{eqnarray} \label{eta}
		&& |\eta_{i}^{(1)}-\eta_{i}^{(2)}| \le l_{\tau}\eta(l_f,l_{\tau}) ||y_{\theta_{i}}^{(2)} - y_{\theta_{i}}^{(2)}||_{\omega},
		\end{eqnarray}
	where $\eta(l_f,l_{\tau}) =  \frac{1+ hl_fe^{l_fh}}{1 - l_{\tau} M_f},$ and $M_f = \sup_{\mathcal D}||f(t,x,\psi)||.$
	\label{lem2}
	\end{lemma}
	
	\begin{proof}   Applying the equation of the moments of discontinuity, the Lipschitz condition, and the result of the last lemma, and assuming without loss of generality that $\eta_{i}^{(1)} \le \eta_{i}^{(2)}$, one can write 
		\[\eta_{i}^{(2)}-\eta_{i}^{(1)} = \tau_i(u_i^{(2)}(\eta_{i}^{(2)})) - \tau_i(u_i^{(1)}(\eta_{i}^{(1)}))  \le \]
		\[l_{\tau}||y_{\theta_{i}}^{(2)} - y_{\theta_{i}}^{(2)}||_{\omega}  +l_{\tau}\int_{\theta_i}^{\eta^{(1)})_i}||f(p,u_i^{(2)}(p),  u_{ip}^{(2)})-f(p,u_i^{(1)}(p),  u_{ip}^{(1)})|| ]dp  + \]
		\[ l_{\tau}\int_{\eta_i^{(1)}}^{\eta_i^{(2)}}||f(p,u_i^{(2)})(p),  u_{ip}^{(2)})|| ]dp  \le l_{\tau}(1+ hl_fe^{l_fh}) ||y_{\theta_{i}}^{(2)} - y_{\theta_{i}}^{(2)}||_{\omega}  + l_{\tau} M_f(\eta_{i}^{(2)}-\eta_{i}^{(1)}). \]
		
		The result of the lemma follows from the last inequality. 
		$\Box$
		
		\end{proof}
	
	Denote  $$\nu (l_f,l_I,l_{\tau}) = [(1+l_I)(e^{l_fh} + l_{\tau}\eta(l_f,l_{\tau})M_f) + l_I (hl_fe^{l_fh} +  l_{\tau}\eta(l_f,l_{\tau}) M_f]e^{l_fh}$$ and  $$\kappa(l_f,l_I,l_{\tau}) = e^{l_fh}(2l_fh +l_I) + (2 +l_I)l_{\tau}\eta(l_f,l_{\tau})M_f  +l_fh\nu(l_f,l_I,l_{\tau}).$$
	
	It is easily seen that $\kappa(l_f,l_I,l_{\tau}) \to 0$  as $l_f,l_I,l_{\tau}\to 0.$
	
	Next, using Lemmas \ref{lem1} and \ref{lem2}, we obtain the following useful result. 
	
	\begin{lemma} For all indices, it holds that \[||J_i(y^{(2)}(\theta_{i}),y_{\theta_{i}}^{(2)}) - J_i(y^{(1)}(\theta_{i}),y_{\theta_{i}}^{(1)})|| \le \kappa(l_f,l_I,l_{\tau}) ||y_{\theta_{i}}^{(2)} - y_{\theta_{i}}^{(2)}||_{\omega}.\]
	
			\end{lemma}
			\begin{proof} Applying representation (\ref{e7}), we obtain the following inequality:

		\[||J_i(y^{(2)}(\theta_{i}),y_{\theta_{i}}^{(2)}) - J_i(y^{(1)}(\theta_{i}),y_{\theta_{i}}^{(1)})|| \le \]\[ \int_{\theta_i}^{\eta_i^{(1)}}||f(p,u_i^{(2)}(p),  u_{ip}^{(2)})-f(p,u_i^{(1)}(p),  u_{ip}^{(1)})|| ]dp  +\]\[\int_{\eta_i^{(1)}}^{\eta_i^{(2)}}||f(p,u_i^{(2)}(p),  u_{ip}^{(2)})|| ]dp +\]\[||I_i(u_i^{(2)}(\eta_i^{(2)}),u_{i\eta_i^{(2)}}^{(2)}) - I_i(u_i^{(1)}(\eta_i^{1}),u_{i\eta_i^{(1)}}^{(1)})|| +\]\[\int_{\theta_i}^{\eta_i^{(1)})}||f(p,v_i^{(2)}(p),  u_{ip}^{(2)})-f(p,v_i^{(1)}(p),  u_{ip}^{(1)})|| ]dp  + \]\[\int_{\eta_i^{(1)}}^{\eta_i^{(2)}}||f(p,v_i^{(2)}(p),  u_{ip}^{(2)})|| ]dp \le \]
		\[ hl_fe^{l_fh} ||y_{\theta_{i}}^{(2)} - y_{\theta_{i}}^{(2)}||_{\omega} +  l_{\tau}\eta(l_f,l_{\tau}) M_f||y_{\theta_{i}}^{(2)} - y_{\theta_{i}}^{(2)}||_{\omega}   + \]\[l_I \Big (e^{l_fh} +   l_{\tau}\eta(l_f,l_{\tau}) M_f \Big)||y_{\theta_{i}}^{(2)} - y_{\theta_{i}}^{(2)}||_{\omega} +\]
		\[\int_{\theta_i}^{\eta_i^{(1)})}||f(p,v_i^{(2)}(p),  u_{ip}^{(2)})-f(p,v_i^{(1)}(p),  u_{ip}^{(1)})|| ]dp  +\int_{\eta_i^{(1)}}^{\eta_i^{(2)}}||f(p,v_i^{(2)}(p),  u_{ip}^{(2)})||.  \]
		
		To proceed, we estimate  $||v_i^{(2)}(t) - v_i^{(1)}(t)||$ for moments common to the intervals of inconsistency.
		
		First, since \[v_i^{(j)}(t) = v_i^{(j)} (\eta_{i}^{(j)}) + \int_{\eta_i^{(j)}}^t f(p,v_i^{(j)}(p),  u_{ip}^{(j)})dp, \] 
		
		we have that 
		
		\[ ||v_i^{(2)}(t) - v_i^{(1)}(t)|| \le ||v_i^{(2)} (\eta_{i}^{(2)}) - v_i^{(1)} (\eta_{i}^{(1)})|| + \]\[ \int_{t}^{\eta_i^{(1)})}||f(p,v_i^{(2)}(p),  u_{ip}^{(2)})- f(p,v_i^{(1)}(p),  u_{ip}^{(1)})||dp  \]
		\[+\int_{\eta_i^{(1)}}^{\eta_i^{(2)}}||f(p,v_i^{(2)}(p),  u_{ip}^{(2)})|| ]dp \le ||u_i^{(2)}(\eta_i^{(2)})-u_i^{(1)}(\eta_i^{(1)})\| \]\[   + \|I_i(u_i^{(2)}(\eta_i^{(2)}), u_{i\eta_i^{(2)}}^{(2)}) -   I_i(u_i^{(1)}(\eta_i^{(1)}), u_{i\eta_i^{(1)}}^{(1)})|| + \]
		\[ \int_{\theta_i}^{\eta_i^{(1)})} l_1^f ||v_i^{(2)}(p) - v_i^{(1)}(p)|| dp + \]\[ \int_{\theta_i}^{\eta_i^{(1)})} l_2^f ||u_{ip}^{(2)} - u_{ip}^{(1)}||_{\omega} dp  + l_{\tau}\eta(l_f,l_{\tau})M_f||y_{\theta_{i}}^{(2)} - y_{\theta_{i}}^{(1)}||_{\omega} \le \]
		\[ [(1+l_I)(e^{l_fh} + l_{\tau}\eta(l_f,l_{\tau})M_f) + l_I (hl_fe^{l_fh} +  l_{\tau}\eta(l_f,l_{\tau}) M_f]e^{l_fh}||y_{\theta_{i}}^{(2)} - y_{\theta_{i}}^{(2)}||_{\omega} + \]\[\int_{t}^{\eta_i^{(1)})} l_1^f ||v_i^{(2)}(p) - v_i^{(1)}(p)|| dp.\]

		 Now, using the Gronwall--Bellman inequality, we obtain 
		 
		 \[ ||v_i^{(2)}(t) - v_i^{(1)}(t)|| \le \]\[[(1+l_I)(e^{l_fh} + l_{\tau}\eta(l_f,l_{\tau})M_f) + l_I (hl_fe^{l_fh} +  l_{\tau}\eta(l_f,l_{\tau}) M_f] e^{l_f( \eta_i^{(1)}-t)} ||y_{\theta_{i}}^{(2)} - y_{\theta_{i}}^{(1)}||_{\omega} \le\]

		 \[ \nu (l_f,l_I,l_{\tau})||y_{\theta_{i}}^{(2)} - y_{\theta_{i}}^{(1)}||_{\omega}. \]
		 
		 Using the last estimate, we can now complete the proof:
		 
		 \[||J_i(y^{(2)}(\theta_{i}),y_{\theta_{i}}^{(2)}) - J_i(y^{(1)}(\theta_{i}),y_{\theta_{i}}^{(1)})|| \le  \]\[  hl_fe^{l_fh} ||y_{\theta_{i}}^{(2)} - y_{\theta_{i}}^{(1)}||_{\omega} + l_{\tau}\eta(l_f,l_{\tau})M_f ||y_{\theta_{i}}^{(2)} - y_{\theta_{i}}^{(1)}||_{\omega} +\] \[l_I \Big (e^{l_fh} +  l_{\tau}\eta(l_f,l_{\tau})M_f \Big)||y_{\theta_{i}}^{(2)} - y_{\theta_{i}}^{(1)}||_{\omega} + \]\[   \int_{\theta_i}^{\eta_i^{(1)})} l_1^f ||v_i^{(2)}(p) - v_i^{(1)}(p)|| dp +  \int_{\theta_i}^{\eta_i^{(1)})} l_2^f ||u_{ip}^{(2)} - u_{ip}^{(1)}||_{\omega} dp  +\]\[ l_{\tau}\eta(l_f,l_{\tau})M_f||y_{\theta_{i}}^{(2)} - y_{\theta_{i}}^{(1)}||_{\omega} \le  \]\[ hl_fe^{l_fh} ||y_{\theta_{i}}^{(2)} - y_{\theta_{i}}^{(1)}||_{\omega} + l_{\tau}\eta(l_f,l_{\tau})M_f ||y_{\theta_{i}}^{(2)} - y_{\theta_{i}}^{(1)}||_{\omega}+\] \[l_I \Big (e^{l_fh} +   l_{\tau}\eta(l_f,l_{\tau})M_f\Big)||y_{\theta_{i}}^{(2)} - y_{\theta_{i}}^{(1)}||_{\omega} +  \]\[hl_f\nu (l_f,l_I,l_{\tau}) ||y_{\theta_{i}}^{(2)} - y_{\theta_{i}}^{(1)}||_{\omega}  +\]\[  hl_fe^{l_fh}||y_{\theta_{i}}^{(2)} - y_{\theta_{i}}^{(1)}||_{\omega} +  l_{\tau}\eta(l_f,l_{\tau}) M_f||y_{\theta_{i}}^{(2)} - y_{\theta_{i}}^{(1)}||_{\omega}   \le \]
		 \[\Big[e^{l_fh}(2l_fh +l_I) + (2 +l_I)l_{\tau}\eta(l_f,l_{\tau})M_f  +l_fh\nu(l_f,l_I,l_{\tau})\Big ]||y_{\theta_{i}}^{(2)} - y_{\theta_{i}}^{(1)}||_{\omega} =\]\[\kappa(l_f,l_I,l_{\tau})||y_{\theta_{i}}^{(2)} - y_{\theta_{i}}^{(1)}||_{\omega}. \]
		 The lemma is proved. $\Box$
\end{proof}

%One can easily find that the initial value problem with $y(t)=y(t,t_0,\phi)$ satisfies the following integral equation 
%
%\begin{eqnarray} \label{equi}
%&& y(t) = \phi(t_0) + \int_{t_0}^{t}f(p,y(p),z_p)dp + \sum_{t_0\le \theta_{i}<t}J_i(y(\theta),y_{\theta_{i}}).
%\end{eqnarray}

\section[Existence and uniqueness]{Verification of existence and uniqueness}\label{sec6} 

Let us consider the problem of existence and uniqueness for the impulsive functional differential equation (\ref{e1}).

Here, we consider the finite interval $[t_0,t_0 + T],$ where $t_0$ is a fixed real number, and $T$ is a fixed positive number.
Assume that the fixed moments $\theta_{i}, i = k,k+1,\ldots,k+P,$ lie in $[t_0,t_0 + T],$ and $\theta_{k+P} < t_0+T-h.$
Thus,  all the surfaces $t=\tau_i(x,x_t), i = k,k+1,\ldots,k+P,$ lie in the strip $[t_0,t_0 + T],$ and there are no other surfaces of discontinuity in it. Fix an initial function $\phi(t): [t_0-\omega,t_0] \to \rr,$ and define the subspace of \( \mathcal{C} \) consisting of the functions $\psi$ such that $||\psi(t) - \phi(t_0)|| < H,$ where $H$ is a positive number. Denote this subspace by \( \mathcal{C}_H \). We consider the initial condition

\begin{eqnarray} \label{ic}
&& x_{t_0} = \phi.
\end{eqnarray}

 As assumed above, all values of the Euclidean norm $||f||$ are bounded by the positive number $M_f.$ Moreover, we assume that $M_I$ is a bound for all maps $||I_i||$ with integer indices. Then, from the definition of the maps $J_i,$ one can easily obtain that  $||J_i(y,y_t)|| \le M_I +2M_fh$ for all indices.

\begin{theorem} \label{existence}
Assume that  $M_fT + (M_I +2M_fh)P < H - hM_f,$ and $l_f(1 + e^{l_fh})T + \kappa(l_f,l_I,l_{\tau})P < 1.$  Then there exists a unique solution of the initial value problem  (\ref{e1}), (\ref{ic}), on the interval $[t_0,t_0 +T].$
\end{theorem}

\begin{proof} First, we prove the assertion for the reduced system (\ref{e3}). To exploit the $B$-equivalence method, we take the following initial condition, identical to 
	(\ref{ic}),
	\begin{eqnarray} \label{ic1}
		&& y_{t_0} = \phi.
	\end{eqnarray}
	
	\begin{remark} \label{H}  In the following discussion, we denote \( H_1 = H - hM_f \). It is important to maintain the correspondence of the equivalent solutions. For the solutions of the original system to lie in the region \( \|x\| < H \), and because of the presence of the auxiliary functions \( u_i \) and \( v_i \), the solutions of the reduced equation must lie in the region \( \|y\| < H_1 \). Therefore, we investigate the reduced equation within the space \( \mathcal{C}_{H_1} \).
		\end{remark}
	 
Now, the problem is reduced to a standard one for impulsive systems with fixed impulse moments, and we can apply the algorithms already well developed for such systems. That is, one can start with the equivalent Cauchy representation (\ref{e8}). Accordingly, introduce the operator  
	\[ \Pi(y) = \phi(t_0) + \int_{t_0}^{t}f(p, y(p),z_p)dp + \sum_{t_0\le \theta_{i}<t}J_i(y(\theta),\phi_{\theta_{i}}), y_{t_0} = \phi(t).\]
	
	If $y \in \mathcal{C}_{H_1},$ then
	
	\[ ||\Pi(y)-  \phi(t_0) ||\le  \int_{t_0}^{t}||f(p, y(p),z_p)||dp + \sum_{t_0\le \theta_{i}<t}||J_i(y(\theta),y_{\theta_{i}})|| <  \] 
	\[ \int_{t_0}^{t}M_fdp + \sum_{t_0\le \theta_{i}<t}(M_I +2M_fh) < H_1 \] for all $t \in [t_0,t_0 +T].$  Thus, the operator maps $\mathcal{C}_{H_1}$ into itself. Let us check that it is a contraction.  
	 
	 If $y_1,y_2 \in   \mathcal{C}_{H_1},$ then 
	 
	 \[ ||\Pi (y_1) -  \Pi (y_2) ||\le  \int_{t_0}^{t}||f(p, y_1(p),z^1_p)  - f(p, y_2(p),z^2_p) ||dp + \]\[\sum_{t_0\le \theta_{i}<t}||J_i(y_1(\theta_i),y_{1\theta_{i}}) - J_i(y_2(\theta),y_{2\theta_{i}})|| <  \] 
	 \[ \int_{t_0}^{t} (l_1^f||y_1(p)  - y_2(p) ||   + l_2^fe^{l_fh}\max_{[t_0,p]}||y_{1s} - y_{1s}||_{\omega})dp + \]\[\sum_{t_0\le \theta_{i}<t}\kappa(l_f,l_I,l_{\tau})\max_{[t_0,t]}||y_{1s} - y_{2s}||_{\omega} \le \]\[  [(l_1^f + l_2^fe^{l_fh})T + \kappa(l_f,l_I,l_{\tau})P]\max_{[t_0,t_0 +T]}||y_{1s} - y_{2s}||_{\omega}.\] 
	 
	 In the last estimate, we have applied Lemma \ref{lem1} and the definition of the function $z(t),$ so that 
	 \[\max_{[t_0,p]}||z^1_{s} - z^2_{s}||_{\omega} \le e^{l_fh}\max_{[t_0,p]}||y_{1s} - y_{2s}||_{\omega}\] for all $p$ from the interval $[t_0,t_0+T]$.

	 Then \[ \max_{[t_0,t_0 +T]}||\Pi (y_1)_s -  \Pi (y_2)_s||_{\omega} < [(l_f + l_fe^{l_fh})T + \kappa(l_f,l_I,l_{\tau})P]\max_{[t_0,t_0 +T]}||y_{1s} - y_{2s}||_{\omega}.\]   That is, $\Pi$ is a contraction in   $\mathcal{C}_{H_1}.$
	 Thus, the assertion is proved for the reduced equation. The final conclusion follows from the $B-$equivalence.	 The theorem is proved.  $\Box$	
\end{proof}

\section{Continuity and stability}\label{sec7}

	A challenge in investigating system (\ref{e1}) is that the moments of discontinuity of different solutions do not, typically, coincide. To explore neighborhoods of solutions of equations with impulses at variable moments, we introduce several concepts of closeness for piecewise continuous functions. They are taken from our works \cite{a0,a10}.
	
\subsection[B-topology]{The topology on the set of discontinuous functions}\label{sec5.4} \index{$B-$topology}

For $a, b \in \mathbb{R}$, the \emph{oriented interval} $\widehat{[a,b]}$ is defined
as $[a,b]$ if $a \le b$ and as $[b,a]$ otherwise.

\begin{definition} Two functions $u,v$ from \( \mathcal{P} \) are said to be $\epsilon-$equivalent on an interval $J \subset \mathbb R$ if
	\begin{itemize}
		\item their discontinuity moments can be numbered so that   $|\theta_i^u-\theta_i^v| < \epsilon$  for all indices;
		\item the inequality $\|u(t)-v(t)\|<\epsilon$ holds for all $t$ that satisfy 
		$t \not \in \widehat{[\theta_i^u,\theta_i^v]}$ for all indices.
	\end{itemize} \label{def1}
\end{definition}

In what follows, we call sets similar to $[\theta_i^u,\theta_i^v]$ \textit{intervals of inconsistency} for a pair of neighboring solutions.

One can also give a less pragmatic but more easily understandable definition:
\begin{definition} Two functions $u,v$ from \( \mathcal{P} \) are said to be $\epsilon-$equivalent on an interval $J \subset \mathbb R$ if
	\begin{itemize}
		\item all their discontinuity moments can be paired so that the distances are less than $\epsilon;$  
		\item the inequality  $\|u(t)-v(t)\|<\epsilon$  holds everywhere outside the intervals of inconsistency.
	\end{itemize} \label{def2}
\end{definition}

Functions satisfying the last definition lie in the $\epsilon-$neighbourhoods of each other.

For small $\epsilon,$ the $\epsilon-$equivalence of two piecewise continuous functions roughly means that they have close discontinuity points and that their values are close at points that are not too close to the discontinuity points.

The topology defined with the aid of $\epsilon-$neighborhoods is called the $B-$topology. One can easily see that it is of the Hausdorff type.
\subsection{Stability when the discontinuity moments do not coincide}
Since the moments of neighboring solutions are not the same, neighborhoods of solutions should be understood in the sense of the $B$-topology. Accordingly, the stability of discontinuous dynamics has to be described in terms of the $B$-topology. 

\begin{definition} \label{stability} A solution $x(t)= x(t,t_0,\phi)$ of the system (\ref{e1}),  which exists on the positive semi-axis $[t_0,\infty),$ is $B$-stable if for each positive $\epsilon$ one can find a positive $\delta$ such that every solution $\bar x(t)=x(t,t_0,\psi)$ of the system exists on the semi-axis and is $\epsilon$-equivalent to $x(t)$ on it, provided that $\|\phi - \psi\|_{\omega} < \delta$ and the initial moment is not a discontinuity point of either solution.  
\end{definition}

\begin{definition}\label{astability}
	A $B$-stable solution $x(t)= x(t,t_0,\phi)$ of system (\ref{e1}) is asymptotically $B$-stable if one can find a positive $\Delta$ such that, for any neighboring solution $\bar x(t)=x(t,t_0,\psi)$ and arbitrary positive $\epsilon,$ there is a moment $t_1$ such that 
	$\bar x(t)$  and   $x(t)$ are $ \epsilon$-equivalent on $[t_1,\infty)$ provided that $\|\phi - \psi\|_{\omega} < \Delta$ and the initial moment is not a discontinuity point of either solution.  
\end{definition}

\begin{definition} \label{utability} A solution $x(t)$ of system (\ref{e1}) is uniformly $B$-stable if the 
	$\delta$ from  Definition \ref{stability} can be chosen independently of  the initial moment.
\end{definition}

\begin{definition}\label{uastability}
	A uniformly $B$-stable solution $x(t)$ of system (\ref{e1}) is uniformly asymptotically $B$-stable if $\Delta$ and  $t_1$ from  Definition \ref{astability}  can be chosen independently of the initial moment.
\end{definition}
\subsection{Continuous dependence on the initial function}
Consider two solutions $x_1(t)= x(t,t_0,\phi_1)$ and $x_2(t)= x(t,t_0,\phi_2)$ of system (\ref{e1}) that are defined on an interval $[t_0,t_0+T].$

\begin{theorem} The solutions $x_1(t)$ and  $x_2(t)$  satisfy the inequality
	\begin{eqnarray} \label{e11}
	&& \|x_1(t) - x_2(t)\| \le \|\phi_{1t_0} -\phi_{2t_0}\|_{\omega}  e^{(l_1^f + l_2^fe^{l_fh})(t-t_0)}\prod_{t_0\le \theta_{i}<t} (1+\kappa(l_f,l_I,l_{\tau})
	\end{eqnarray}
	on the interval $[t_0,t_0+T],$ except possibly at points of the intervals of inconsistency, that is, between the moments at which the solutions meet the same surface of discontinuity. 
\end{theorem}
\begin{proof}  By (\ref{e8}), the solutions $y_1(t)= y(t,t_0,\phi_1)$ and  $y_2(t)  = y(t,t_0,\phi_2)$  of system (\ref{e3}) satisfy the equations
	
	\begin{eqnarray} \label{equi1}
		&& y_j(t) = \phi_j(t_0) + \int_{t_0}^{t}f(p,y_j(p),z_p^j)dp + \sum_{t_0\le \theta_{i}<t}J_i(y_j(\theta),y_{j\theta_{i}}), j =1,2.
	\end{eqnarray}
	Consequently, arguing as in the proof of Lemma \ref{lem1}, one can obtain
	
	\[ \|y_1(t) -y_2(t)\| \le  \|\phi_{1t_0} -\phi_{2t_0}\|_{\omega}  + \int_{t_0}^{t}\| f(p,y_1(p),z_p^1) -f(p,y_2(p),z_p^2)\|dp +\]\[ \sum_{t_0\le \theta_{i}<t}\|J_i(y_1(\theta),y_{1\theta_{i}}) - J_i(y_2(\theta),y_{2\theta_{i}})\| \le   \|\phi_{1t_0} -\phi_{2t_0}\|_{\omega}   + \]\[\int_{t_0}^{t} (l_f^1 + l_f^2e^{l_fh})\| y_1(p) -y_2(p)\|_{\omega}dp +\sum_{t_0\le \theta_{i}<t}\kappa(l_f,l_I,l_{\tau}) ||y_{\theta_{i}}^{(2)} - y_{\theta_{i}}^{(1)}||_{\omega}.  \]
	
	Now, applying the Gronwall--Bellman lemma for piecewise continuous functions \cite{a10}, one obtains 
	
		\begin{eqnarray} \label{e12}
		&& \|y_1(t) -y_2(t)\| \le \|\phi_{1t_0} -\phi_{2t_0}\|_{\omega}e^{(l_f^1 + l_f^2e^{l_fh})(t-t_0)}\Pi_{t_0\le \theta_{i}<t} (1+\kappa(l_f,l_I,l_{\tau}).
	\end{eqnarray}
	The proof is now completed by the $B-$equivalence of systems (\ref{e1}) and (\ref{e3}).  
	$\Box$
\end{proof}

The last theorem implies that  

\begin{eqnarray} \label{e13}
	&& \|x_1(t) -x_2(t)\| \le  \|\phi_{1t_0} -\phi_{2t_0}\|_{\omega}e^{(l_f^1 + l_f^2e^{l_fh})T} (1+\kappa(l_f,l_I,l_{\tau})^m.
\end{eqnarray}
for all moments outside the intervals of inconsistency, where $m$ is the number of surfaces of discontinuity that intersect the domain of the system with  $t_0 \le t\le t_0+T.$

Let $\eta_{i}^{(1)}$ and $\eta_{i}^{(2)}$ be the discontinuity points of the solutions $x_1$ and $x_1.$ Using formula (\ref{eta}), one can obtain  
\begin{eqnarray} \label{e14}
|&& \eta_{i}^{(1)}-\eta_{i}^{(2)}| \le \nonumber\\
&&  l_{\tau}\eta(l_f,l_{\tau}) e^{(l_f^1 + l_f^2e^{l_fh})T} (1+\kappa(l_f,l_I,l_{\tau})^m\|\phi_{1t_0} -\phi_{2t_0}\|_{\omega}.
\end{eqnarray}
 Inequalities (\ref{e10}) and  (\ref{e13})  prove that the solutions of equation (\ref{e3}) depend continuously on the initial function on the finite interval in the $B-$topology.  
\section{Periodic quasilinear systems} \label{sec8} 

This section illustrates the usefulness of the equivalence method on a specific problem. We consider a quasilinear model, characterized by the fact that quasilinearity is imposed on every component of the system, including the delay term. The proofs of the general assertions below closely parallel those given in the previous sections for the original model (\ref{e1}).
\subsection{Generalities}

Consider the system

\begin{eqnarray}
	&& x' = A(t)x +  f(t,x,x_t), t \neq \theta_{i} + \tau_i(x,x_t),\nonumber\\
	&& \Delta x \vert_{t = \theta_{i} + \tau_i(x,x_t)}  = B_ix + I_i(x,x_t).
	\label{qe1}
\end{eqnarray}

Assume that \[\sup_{\rr}||A(t)|| + \sup_{\zz}||B_i|| = N,\] where $N$ is a positive number. The system will be considered in the region $(t,x) \in \mathbb{R}\times\mathbb{R}^n$ and $||x|| < H,$ where $H$ is a fixed positive number, with the set $\mathcal{P}$ consisting of all piecewise continuous functions uniformly bounded on $\mathbb{R}$ by $H.$ Accordingly, we consider $\mathcal{C}$ as the set of all functions on the segment $[-\omega,0]$ such that $\|\centerdot\|_{\omega}<H.$  Assume that, in this region, all the functions $\tau_i(x,x_t)$ are non-negative and, for a positive number $h,$ it holds that  $\sup_{\mathbb{R}^n\times \mathcal C}\tau_{i}(x,\phi) - \theta_{i} \le h.$

The function $f$ in the system satisfies the Lipschitz condition in the second and third arguments, that is, for any vectors $x$ and $y$ and functions $\phi(t)$ and $\psi$ from $\mathcal{C},$ it holds that 
\[||f(t,x,\phi) -f(t,y,\psi)|| \le l_1^f ||x-y||   +  l_2^f ||\phi -\psi||_{\omega}.\] 

Because of the inequality $||x(t)-y(t)|| \le ||x_t-y_t||_{\omega},$ we shall also use in what follows the more compact inequality 
\[ |f(t,x(t),x_t) -f(t,y(t),y_t|| \le   l_f ||x_t-y_t||_{\omega}, \] where $l_f = l_1^f + l_2^f.$ Similarly, the following relations are basic for the research:
\[ |I_i(x,\phi) -I_i(y,\psi)|| \le  l_1^I ||x-y||   +  l_2^I ||\phi -\psi||_{\omega}, \]
\[ |\tau_i(x, \phi) -\tau_i(y,\psi|| \le l_1^{\tau} ||x-y||   +  l_2^{\tau}  ||\phi -\psi||_{\omega},\]
for all $i \in \mathbb{Z},x,y, \in \mathbb{R}^n, \phi,\psi \in \mathcal{C},$

and
\[ |I_i(x(t),x_t) -I_i(y(t),y_t|| \le  l_1^I ||x(t)-y(t)||   +  l_2^I ||x_t-y_t||_{\omega}  \le l_I||x_t-y_t||_{\omega}.\]
\[ |\tau_i(x(t),x_t) -\tau_i(y(t),y_t|| \le l_1^{\tau} ||x(t)-y(t)||   +  l_2^{\tau}  ||x_t-y_t||_{\omega} \le l_{\tau} ||x_t-y_t||_{\omega},\]
which are valid for all indices.

Besides the last system, we use the system

\begin{eqnarray}
	&& u' = A(t)u +  f(t,u,u_t),	
	\label{qe2}
\end{eqnarray}
and its solutions $u_i(t)= u(t,\theta_{i}, y_{\theta_{i}}), i \in \zz,$ for $\theta_{i}\le t \le \eta_{i},$ where  $\eta_i$ are the meeting points, such that $\eta_i = \theta_i+  \tau_i(u_i(\eta_i),u_{\eta_i}).$  Moreover, we use the solution $v_i(t)= v(t,\eta_i, (I +B_i)u_i(\eta_i) +  I_i(u_i(\eta_i),u_{i\eta_i}))$  of the system of ordinary differential equations
\begin{eqnarray}
	&& v' = A(t)v +  f(t,v,u_t),	
	\label{qe3}
\end{eqnarray}
on the interval $\theta_{i}\le t \le \eta_{i}.$
Now, we introduce the following reduced system:
\begin{eqnarray}
	&& y' = A(t)y +  f(t,y,z_t), t \neq \theta_i,\nonumber\\
	&& \Delta y \vert_{t = \theta_i}  = B_iy + J_i(y,y_t).
	\label{qe4}
\end{eqnarray}
where $z(t) = y(t)$ for all real moments of time, except possibly on the intervals $(\theta_{i},\eta_{i}]$ with integer indices, and $z(t)= u_i(t)$ if $t$ belongs to the intervals of inconsistency  $[\theta_{i},\eta_i).$ 
The maps are defined as 
\begin{eqnarray}
	&& J_i(y(\theta_{i}),y_{\theta_i})= (I+B_i)\int_{\theta_{i}}^{\eta_{i}}(A(p)u_i(p) + f(p,u_i(p),u_{ip}))dp 
	 +\nonumber\\
	 && I_i(y(\theta_{i})+ 	\int_{\theta_{i}}^{\eta_{i}}(A(p)u_i(p) + f(p,u_i(p),u_{ip})dp) + \nonumber\\
	 && 	 \int_{\eta_{i}}^{\theta_{i}}(A(p)v_i(p) + f(p,v_i(p),u_{ip})dp. 
	\label{qe6}
\end{eqnarray}

From the general discussion in the previous sections, it follows that systems (\ref{qe1}) and (\ref{qe4}) are $B$-equivalent.
It remains to specify that, owing to the role and definition of the functions $u_i(t),v_i(t)$, equation (\ref{qe4}) should be considered in the domain where $\|y\| < H - h(NH+M_f) = H_1,$ where $M_f = \sup_{\mathbb{R}\times \mathbb{R}^n\times \mathcal C}||f(t,x,\psi)||.$ In other words, to prove a certain dynamical property of system (\ref{qe1}), we have to check that it holds for the dynamics satisfying the last inequality.   The proofs of Lemmas~\ref{lemp1}--\ref{lemp3} below are analogous to those of their counterparts in Section \ref{sec5}, so we omit them.

\begin{lemma} \label{lemp1} Let $u_i^{(1)} = u(t,\theta_i,y^{(1)}_{\theta_{i}})$ and $u_i^{(2)} = u(t,\theta_i,y^{(2)}_{\theta_{i}})$ be solutions of equation (\ref{qe2}). Then the functions  $u_i^{(2)}(t)$ and $u_i^{(1)}(t)$ satisfy the following inequalities:  
	\begin{eqnarray}\label{a3}
	&& ||u_i^{(2)}(t)-u_i^{(1)}(t)|| =||u(t,\theta_{i},y^{(2)}_{\theta_{i}}) - u(t,\theta_{i},y^{(1)}_{\theta_{i}})|| \le \nonumber\\
	&& e^{(N+l_f)h} ||y_{\theta_{i}}^{(2)} - y_{\theta_{i}}^{(1)}||_{\omega},
	\end{eqnarray}
	 and 
	 \begin{eqnarray}\label{a4}
	 	&&||u_{it}^{(2)}(t)-u_{it}^{(1)}(t)||_{\omega}  \le e^{(N+l_f)(t-\theta_i)} ||y_{\theta_{i}}^{(2)} - y_{\theta_{i}}^{(1)}||_{\omega}  \le \nonumber\\
	 	&& e^{(N+l_f)h} ||y_{\theta_{i}}^{(2)} - y_{\theta_{i}}^{(1)}||_{\omega},
	 \end{eqnarray}
	for all indices, if the argument $t$ is common to the functions.   \label{lemq1}
\end{lemma}

\begin{lemma} \label{lemp2} Let $\eta_{i}^{(1)}$ and $\eta_{i}^{(2)}$ be the moments at which the functions $u_i^{(1)}(t) = u(t,\theta_i,y^{(1)}_{\theta_{i}})$ and $u_i^{(2)}(t) = u(t,\theta_i,y^{(2)}_{\theta_{i}})$ meet the surface of discontinuity $t= \tau_i(y(t),y_t),$ respectively.  Then the meeting moments satisfy the following relation:
	\[|\eta_{i}^{(1)}-\eta_{i}^{(2)}| \le \lambda(l_f,l_{\tau}) ||y_{\theta_{i}}^{(2)} - y_{\theta_{i}}^{(1)}||_{\omega},\]
	\label{lemq2}
\end{lemma}
where $\lambda(l_f,l_{\tau}) = l_{\tau}\frac{1 +N +  l_fe^{(N+l_f)h}}{1 - l_{\tau} (NH+M_f)}.$

Denote  \[\nu(l_f,l_I,l_{\tau}) = (2+l_I)\lambda(l_f,l_{\tau})(NH +M_f) +  e^{(N+l_f)h}[1+ l_I +h(N+l_f)] .\]

\begin{lemma} \label{lemp3} For all indices it is true that  \[||J_i(y^{(2)}(\theta_{i}),y_{\theta_{i}}^{(2)}) - J_i(y^{(1)}(\theta_{i}),y_{\theta_{i}}^{(1)})|| \le \kappa(l_f,l_I,l_{\tau}) ||y_{\theta_{i}}^{(2)} - y_{\theta_{i}}^{(1)}||_{\omega},\]
\end{lemma}
where \[\kappa(l_f,l_I,l_{\tau}) =  (N+l_f) e^{(N+l_f)h}(h (\sqrt{n}+N) +l_I) + \lambda(l_f,l_{\tau})(NH+M_f)( 2+\sqrt{n}+N) + \]\[h(N +l_f)   \nu(l_f,l_I,l_{\tau}). \]
The absence of beating for the system is guaranteed by the following result, which is a direct corollary of Lemma  \ref{abslem}.

\begin{lemma}\label{qabslem}
	There is no  beating for system (\ref{qe1}) provided that  
	\begin{itemize} 
		\item	$l_{\tau}(NH +M_f) <1.$
		\item   $\tau_{i}((I+B_i)x + I_i(x,\phi),\phi) \le \tau_{i}(x,\phi)$ for all indices,  $x$ and $\phi$ from $\rr$ and $\mathcal{C}$ respectively.
\end{itemize}
\end{lemma}
\subsection{Periodic solutions}

Now, assume that system (\ref{qe1}) is periodic, that is, there exist  a positive integer $m$ and a positive  real number $T$ such that $A(t+T) =A(t), B_{i+m} = B_{i}, f(t+T,x,\phi) = f(t,x,\phi), \tau_{i+m}(x,\phi) =  \tau_{i}(x,\phi),$ and $\theta_{i+m} = \theta_{i} +T,$ for all $t,i,x$ and $\phi$ under consideration. 

According to Lemma \ref{lemper}, the reduced system (\ref{qe4}) is $T$-periodic, so that, in addition to the properties listed above, it holds that  $J_{i+m}(y,y_t) = J_{i}(y,y_t) $ for all indices.

Due to periodicity, there exists a positive constant $\bar \theta$ such that $\theta_{i+1} - \theta_{i}\ge \bar \theta,$ for all indices. 
	The transition matrix $X(t,s)$ of the associated homogeneous  system  
	\begin{eqnarray} 
		&&x' = A(t)x, t \neq \theta_i,\nonumber\\
		&&\Delta x |_{t  = \theta_i} = B_ix,
	\end{eqnarray}
	satisfies the following inequality, 
				\begin{eqnarray} \label{eval1}
		&&\|X(t,s)\| \le K {\rm e}^{-\gamma (t-s)}, s \le t,
	\end{eqnarray}	
	where $K$ and $\gamma$ are positive real numbers.
	
	In what follows, we will also use the notation $M_I = \sup_{\mathbb{Z}\times \mathbb{R}^n\times \mathcal C}||I_i(x,\psi)||.$

	The crucial assumptions for what follows are the following inequalities:
	
	\begin{itemize}
		\item $ \frac{KM_f}{\gamma}  + K[h(\sqrt{n} +N)(N(H -h(NH+M_f)) +M_f) +M_I] \frac{{\rm e}^{ \bar{\theta}\gamma}}{1 -{\rm e}^{-\bar \theta \gamma}} < H -h(NH+M_f);$
		\item $K[\frac{l_f}{ \gamma} + \frac{\kappa(l_f,l_I,l_{\tau}){\rm e}^{\bar{\theta} \gamma}}{1 -{\rm e}^{-\bar \theta  \gamma}}]
		<1;$		
		\item $ Kl_f  +\frac{ \ln(1+K\kappa(l_f,l_I,l_{\tau}))}{\bar \theta}< \gamma.$
	\end{itemize}

\begin{lemma} \label{q3}
 If all the conditions assumed above are valid, then there exists a unique asymptotically stable $T$-periodic solution of the system (\ref{qe4}).
\end{lemma}	

\begin{proof} Let us define the subset $\mathcal{P}_T$ of $T-$periodic functions from $\mathcal{P}$ such that $\sup_{\mathbb{R}}\|\phi(t)\| \le H_1,$ where $H_1 = H-h(NH+M_f),$ with the common discontinuity moments $\theta_{i}$ for all integer indices. 
	 Define on the set $\mathcal{P}_{T}$ an operator $E$ such that, if  $\xi$ is an element of the set,  then  
\begin{eqnarray}\label{int11}
	&&E \xi(t)=\int_{-\infty}^{t}X(t,s)f(s,\xi(s),z_s)ds+\sum\limits_{\theta_i<t}X(t,\theta_i+)J_i(\xi(\theta_i),\xi_{\theta_{i}}).
\end{eqnarray}
Let us show that $E:\mathcal{P}_{T} \to \mathcal{P}_{T}.$ 
%Indeed, it is easy to see that $E \xi(t)$ is a member of the space 
%$\mathcal{P}.$   
First, we have  
\[\|E \xi(t)\| \le \int_{-\infty}^{t}  K {\rm e}^{- \gamma (t-p)}M_fdp+\sum\limits_{\theta_i<t}K {\rm e}^{- \gamma (t-\theta_i)}[h(\sqrt{n} +N)(NH_1 +M_f) +M_I] =
\] \[\frac{KM_f}{\gamma}  + K[h(\sqrt{n} +N)(NH_1 +M_f) +M_I] \frac{{\rm e}^{ \bar{\theta}\gamma}}{1 -{\rm e}^{-\bar \theta \gamma}} < H_1.\]  

Next, it is easy to verify that the image is also a periodic function: 

\[ E \xi(t+T)=\int_{-\infty}^{t+T}X(t+T,s)f(s,\xi(s),z_s)ds+\sum\limits_{\theta_i<t+T}X(t+T,\theta_i+)J_i(\xi(\theta_i),\xi_{\theta_{i}}) = \] 
\[ \int_{-\infty}^{t}X(t,s+T)f(s+T,\xi(s+T),z_{s+T})ds+\sum\limits_{\theta_i<t}X(t,\theta_{i+m}+)J_i(\xi(\theta_{i+m}),\xi_{\theta_{i+m}}) = \]
\[\int_{-\infty}^{t}X(t,s)f(s,\xi(s),z_s)ds+\sum\limits_{\theta_i<t}X(t,\theta_i+)J_i(\xi(\theta_i),\xi_{\theta_{i}}) = E \xi(t).  \]
Now, we show that $E$ is a contraction. If  $\xi_1(t), \xi_2(t) \in \mathcal{P}_{T},$ then
\[\|E \xi_1(t) - E \xi_2(t)\| \le  \int_{-\infty}^{t}  Kl_f{\rm e}^{- \gamma (t-p)} \|\xi_1(p) - \xi_2(p)\|_{\omega} dp+
\]

\[\sum\limits_{\theta_i<t}K \kappa(l_f,l_I,l_{\tau}) {\rm e}^{- \gamma (t-\theta_i)}\|\xi_1(\theta_i) - \xi_2(\theta_i)\|_{\omega}  <
\]

\[K	[\frac{l_f}{ \gamma} + \frac{\kappa(l_f,l_I,l_{\tau}){\rm e}^{ \gamma}}{1 -{\rm e}^{-\bar \theta \gamma}}]\sup_{\mathbb{R}}\|\xi_1(\tau) - \xi_2(\tau)\|.
\]

That is, $E$ is a contraction, and the sequence $\xi^k(t),\xi^0(t)\equiv 0,  \xi^{k+1}(t)  = E \xi^k(t), k =0,1,\ldots,$ converges to the unique bounded periodic solution $\zeta(t)$ of system (\ref{qe4}) such that  $\|\zeta(t)\| < H_1.$

$2.$ Assume that $\psi(t)$ is another solution of system  (\ref{qe4}). Then 
\[\zeta(t) =  X(t,t_0)\zeta(t_0) +   \int_{t_0}^{t}X(t,p)f(p,\zeta(p),\zeta_{p})dp+\sum\limits_{t_0\le \theta_i <t}X(t,\theta_i+)J_i(\zeta(\theta_{i}),\zeta_{\theta_i}))\]
and 
\[\psi(t) =  X(t,t_0)\psi(t_0) +   \int_{t_0}^{t}X(t,p)f(p,\psi(p),\psi_{p})dp+\sum\limits_{t_0\le \theta_i <t}X(t,\theta_i+)J_i(\psi(\theta_{i}),\psi_{\theta_i}))\]
Now, we have that 
\[\|\zeta(t)- \psi(t)\|_{\omega} \le   K {\rm e}^{- \gamma (t-t_0)}\|\zeta(t_0)- \psi(t_0)\|_{\omega}  + \int_{t_0}^{t}K l_f{\rm e}^{- \gamma (t-p)}\|\zeta(p)- \psi(p)\|_{\omega} dp+\]\[\sum\limits_{t_0\le \theta_i <t}K \kappa(l_f,l_I,l_{\tau}){\rm e}^{- \gamma (t-\theta_i)}\|\zeta(\theta_i)- \psi(\theta_i)\|.
\]
Denote $u(t) = \|\zeta(t)- \psi(t)\|_{\omega}{\rm e}^{\gamma t}$ in the last formula and apply the Gronwall--Bellman lemma for piecewise continuous functions \cite{a10} to obtain 
\[\|\zeta(t)- \psi(t)\|_{\omega} \le  K{\rm e}^{\kappa\gamma}  {\rm e}^{-(\gamma -Kl_f  -\frac{ \ln(1+K\kappa(l_f,l_I,l_{\tau}))}{\bar \theta})(t-t_0)}\|\zeta(t_0)- \psi(t_0)\|_{\omega}. 
\]
Thus, we have verified that there exists a unique asymptotically stable periodic solution $\zeta(t)$ of system (\ref{qe4}). $\Box$
\end{proof}

\begin{theorem} \label{theorbd2} If all the previously stated conditions are valid,  then there exists a unique $B$-asymptotically stable $T$-periodic solution to the system (\ref{qe1}).
\end{theorem}
\begin{proof} By the $B$-equivalence and the periodicity of both systems, model (\ref{qe1}) admits a $T$-periodic solution $x_0(t)$, which satisfies the condition $\|x_0(t)\| \le H$ everywhere, including the intervals of inconsistency. Moreover, its discontinuity points $\eta_{0i}$ satisfy $\eta_{0(i+m)} = \eta_{0i} + T$ for all indices. 
	
	Next, let us examine the $B$-asymptotic stability of this solution. Assume that $y(t)$ is a neighboring solution of the periodic solution $\zeta(t)$, and let $x(t)$ be the solution corresponding to $y(t)$ through the equivalence. It remains to note that, according to Lemma \ref{lemq2}, the following holds:
		\[|\eta_{i}-\eta_{0i}| \le \lambda(l_f,l_{\tau}) ||y_{\theta_{i}} - \zeta_{\theta_{i}}||_{\omega},\]
	where  $\eta_{i}$ are the discontinuity moments of $x(t)$. $\Box$
\end{proof}

\section{An example} \label{sec9} 
 To illustrate the theoretical benefits of the above results, first of all of the last theorem, we find conditions for the existence and stability of a periodic solution of the following system:
 	\begin{eqnarray}\label{49}
 	&&x_1' = -x_2 + a\sin(x_2(t-2)),\nonumber\\
 	&&x_2' = x_1 +b\cos(x_1(t-3)), t \ne \pi i + c(x_1(t-1)^2 + x_2(t-1)^2),	\nonumber\\
 	&&\Delta x_1|_{t = \pi i + c(x_1(t-1)^2 + x_1(t-1)^2)} = k x_1 + d\arctan(x_2(t-\pi)),\nonumber\\
 	&&\Delta x_2|_{t = \pi i + c(x_1(t-1)^2 + x_2t-1)^2)} = k x_2 + e\arctan(x_1(t-2\pi)).
 \end{eqnarray}
 
 One can find that, in the framework of system (\ref{e1}), $\omega= 2\pi,  M_f = \sqrt{a^2+b^2}, M_I = \pi\sqrt{d^2+e^2} , h= cH^2( \sqrt{2}H +  \sqrt{a^2 +b^2}), l_f = \sqrt{a^2+b^2}, l_I = \sqrt{d^2+e^2}, l_{\tau} = 2cH, (T,m) = (2\pi,2), H_1 = H- cH^2( \sqrt{2}H +  \sqrt{a^2 +b^2}).$ where $H <1$ is the bound of the domain in the space variable. To simplify the evaluations, we consider $-1<k<0.$  Then  $N = \sqrt{2}.$
By the result of Example $4.1.3$ in \cite{a10}, the monodromy matrix of the adjoint impulsive homogeneous system of the model is
 \begin{eqnarray}\label{51}
 	&& X(2\pi) = \left(\begin{array}{cc} \cos 2\pi& -\sin 2\pi\\ \sin 2\pi& \quad \cos 2\pi 
 	\end{array} \right)(1+k)^2 =  \left(\begin{array}{cc} 1 \quad 0\\ 0 \quad 1 
 	\end{array} \right)(1+k)^2.
 \end{eqnarray}
and the double multiplier is  $\rho = (1+k)^2,$ and for the exponential decay of the transition matrix it is sufficient that $-1 < k < 0,$ in which case

 \begin{eqnarray}\label{tr}
	&& \|X(t,s)\| =\| \left(\begin{array}{cc} \cos (t-s) & -\sin (t-s)\\ \sin (t-s)& \quad \cos (t-s) 
	\end{array} \right)(1+k)^{i([s,t))}\| \le \nonumber\\
	&&\sqrt{2}\exp(\frac{1}{\pi}\ln(1+k)(t-s)).
\end{eqnarray} 
where $i([s,t)$ is the number of impulse moments in the interval $[s,t).$ Thus, to apply the conditions of the theorem, we take $K =  \sqrt{2}, \gamma = -\frac{1}{\pi}\ln(1+k).$

To avoid beating, the following inequality is needed:

\[2cH(\sqrt{2}H + \sqrt{a^2+b^2}) < 1.\]

Since the term $x(t)$ is absent from the equation $t = \pi i + c\|x(t-1)\|^2$, the second condition of Lemma \ref{qabslem} is immediately satisfied.

\begin{figure}
	\centering
	\includegraphics[scale=0.3]{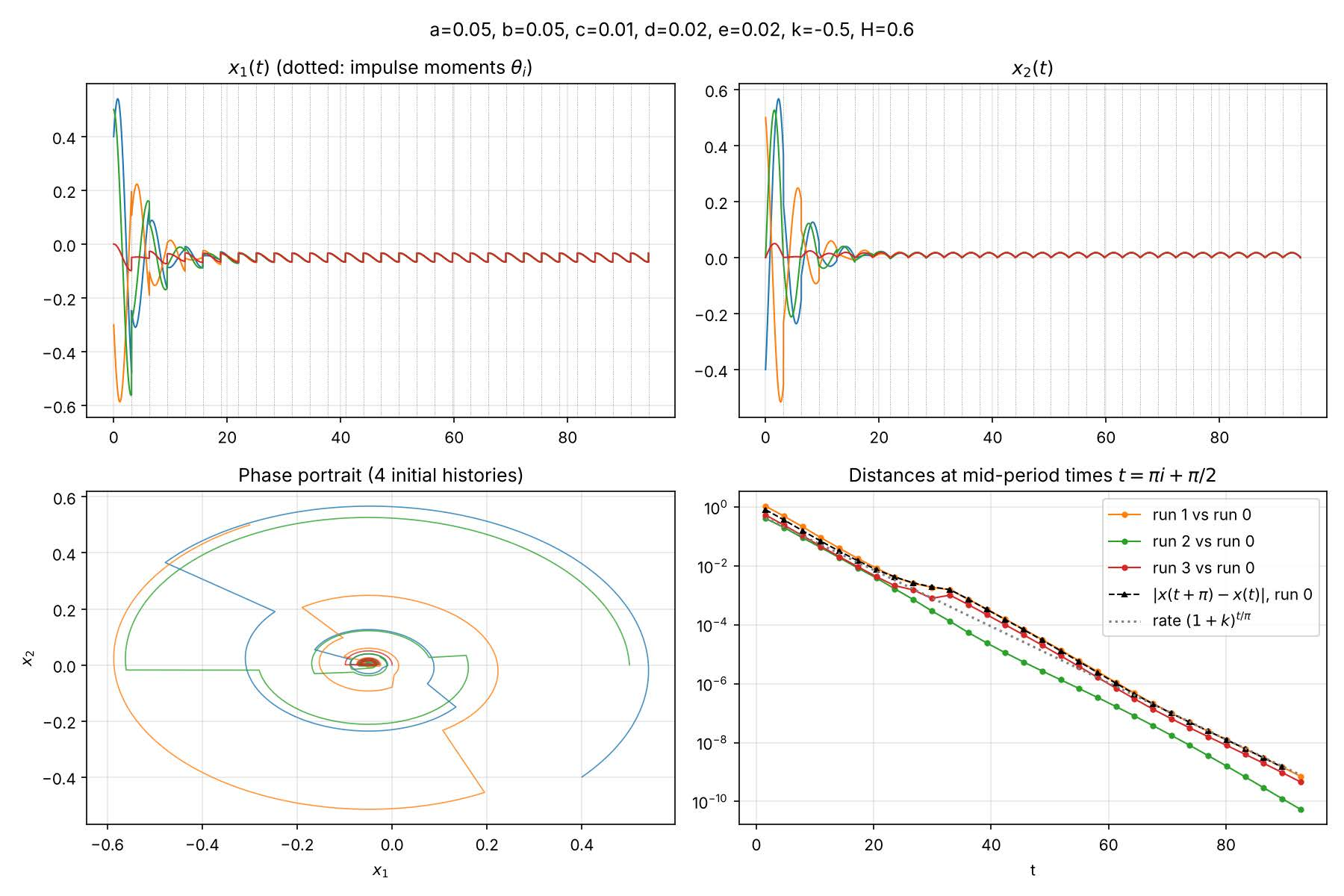}
	\renewcommand{\figurename}{Figure}
	\caption{The coefficients $a=b=0.05, c = 0.01, d=e=0.02, k= -0.5,$ the ball radius $H= 0.6.$ The four pairs of initial functions  on $[-2\pi,0]$ are $(0.4,-0.4),(-0.3,0.5), (0.5\cos s,0.5\sin s), (0,0)$. }
	\label{fig1}
\end{figure}

The invariance condition is

\[ -\frac{\sqrt{2(a^2+b^2)} }{\ln(1+k)}+ [4cH^2( \sqrt{2}H +  \sqrt{a^2 +b^2})(\sqrt{2}(H- cH^2( \sqrt{2}H +  \sqrt{a^2 +b^2})\sqrt{a^2+b^2})+\]\[ \sqrt{a^2+b^2}) + \sqrt{2}\pi \sqrt{d^2+e^2}] \frac{e^{- \frac{\ln(1+k)}{\pi} }}{1 - e^{\ln(1+k)}} < \]
\[ H- cH^2( \sqrt{2}H +  \sqrt{a^2 +b^2})\sqrt{a^2+b^2}.\]

The contraction condition is

\[ -\frac{\sqrt{2(a^2+b^2)} }{\ln(1+k)}+ \Big[(\sqrt{2} +    \sqrt{a^2+b^2})e^{cH^2( \sqrt{2}H +  \sqrt{a^2 +b^2})(\sqrt{2} +    \sqrt{a^2+b^2})}(cH^2( \sqrt{2}H +  \]\[\sqrt{a^2 +b^2})2\sqrt{2} +  \sqrt{d^2+e^2}) + \]\[\frac{2cH(1 +\sqrt{2} + \sqrt{a^2+b^2}) e^{cH^2( \sqrt{2}H +  \sqrt{a^2 +b^2})(\sqrt{2} +    \sqrt{a^2+b^2})} )}{1 - cH^2( \sqrt{2}H +  \sqrt{a^2 +b^2})(\sqrt{2}H +    \sqrt{a^2+b^2})}(\sqrt{2}H +    \]\[  \sqrt{a^2+b^2})(2+ \sqrt{2})+cH^2( \sqrt{2}H +  \sqrt{a^2 +b^2})(\sqrt{2} +   \]\[ \sqrt{a^2+b^2})^2[\frac{2cH(1 +\sqrt{2} + \sqrt{a^2+b^2}) e^{cH^2( \sqrt{2}H +  \sqrt{a^2 +b^2})(\sqrt{2} +    \sqrt{a^2+b^2})} )}{1 - cH^2( \sqrt{2}H +  \sqrt{a^2 +b^2})} + \]\[ e^{cH^2( \sqrt{2}H +  \sqrt{a^2 +b^2})(\sqrt{2} +    \sqrt{a^2+b^2})}(1+ \]\[\sqrt{d^2+e^2} + cH^2( \sqrt{2}H +  \sqrt{a^2 +b^2})(\sqrt{2} +    \sqrt{a^2+b^2})]\Big]  \frac{  \sqrt{2} e^{- \frac{\ln(1+k)}{\pi} }}{1 - e^{\ln(1+k)}} < 1.\]
Finally, the stability condition is
 \[\sqrt{2(a^2+b^2)} + \frac{1}{\pi} \ln(1 + \sqrt{2}[(\sqrt{2} +    \sqrt{a^2+b^2})e^{cH^2( \sqrt{2}H +  \sqrt{a^2 +b^2})(\sqrt{2} +    \sqrt{a^2+b^2})}(cH^2( \sqrt{2}H + \]\[ \sqrt{a^2 +b^2})2\sqrt{2} +           \sqrt{d^2+e^2}) + \]\[\frac{2cH(1 +\sqrt{2} + \sqrt{a^2+b^2}) e^{cH^2( \sqrt{2}H +  \sqrt{a^2 +b^2})(\sqrt{2} +    \sqrt{a^2+b^2})} )}{1 - cH^2( \sqrt{2}H +  \sqrt{a^2 +b^2})}(2+ \sqrt{2})+ \]\[ cH^2( \sqrt{2}H +  \sqrt{a^2 +b^2})(\sqrt{2} +  \]\[  \sqrt{a^2+b^2})^2[\frac{2cH(1 +\sqrt{2} + \sqrt{a^2+b^2}) e^{cH^2( \sqrt{2}H +  \sqrt{a^2 +b^2})(\sqrt{2} +    \sqrt{a^2+b^2})} )}{1 - cH^2( \sqrt{2}H +  \sqrt{a^2 +b^2})(\sqrt{2}H +    \sqrt{a^2+b^2})}( \sqrt{2}H +    \sqrt{a^2+b^2} ) +\]\[  e^{cH^2( \sqrt{2}H +  \sqrt{a^2 +b^2})(\sqrt{2} +    \sqrt{a^2+b^2})}(1+ \sqrt{d^2+e^2} + cH^2( \sqrt{2}H +  \sqrt{a^2 +b^2})(\sqrt{2} +  \]\[  \sqrt{a^2+b^2})])]) < -\frac{\ln(1+k)}{\pi} .\]

The four inequalities ensuring the absence of beating, invariance, contraction, and stability are satisfied when the coefficients $a$, $b$, $c$, $d$, and $e$ are sufficiently small. These coefficients are the Lipschitz constants of all nonlinearities in the model. If needed, one can also take the parameter $h$ small; it measures the ``flatness'' of the surfaces of discontinuity. The conditions obtained in this study are therefore constructive.

To illustrate the above conditions, we choose $a = b = 0.05$, $c = 0.01$, $d = e = 0.02$, $k = -0.5$, and the ball radius $H = 0.6$. We run simulations with four pairs of initial functions defined on $[-2\pi, 0]$: $(0.4, -0.4)$, $(-0.3, 0.5)$, $(0.5\cos s, 0.5\sin s)$, and $(0, 0)$. Figure \ref{fig1} shows the results: all  non-periodic solutions are attracted to the periodic solution, shown in red.

\end{document}